\documentclass[final,1p]{elsarticle}
\usepackage{amssymb}
\usepackage{amsmath}
\usepackage{amsthm}
\usepackage{lineno}
\usepackage{latexsym}
\usepackage{cases}
\usepackage{bm}
\usepackage[ruled,lined]{algorithm2e}
\usepackage{algorithmic}
\usepackage{array}
\usepackage[colorlinks,linkcolor=blue, anchorcolor=blue, citecolor=blue]{hyperref}
\usepackage{color,tabularx}
\usepackage{booktabs}
\usepackage{subfigure}
\usepackage{multirow}
\usepackage{stmaryrd}
\usepackage[T1]{fontenc}
\biboptions{numbers,sort&compress}
\usepackage{graphicx} 
\usepackage{adjustbox}
\graphicspath{{./figure/}}
\allowdisplaybreaks

\newtheorem{theorem}{Theorem}[section]
\newtheorem{corollary}[theorem]{Corollary}
\newtheorem{lemma}[theorem]{Lemma}

\theoremstyle{definition}

\theoremstyle{remark}
\newtheorem{remark}[theorem]{Remark}
\numberwithin{equation}{section}
\begin{document}    
  \begin{frontmatter}

  \title{An efficient energy-stable finite element scheme for the thermodynamically consistent non-isothermal Cahn--Hilliard--Navier--Stokes system with variable density}

  \author[OUC]{Meiting Wang} \ead{wmt@stu.ouc.edu.cn}
  \author[HENU,CAM]{Guang-an Zou} \ead{zouguangan@henu.edu.cn}
 \author[OUC,LAB]{Hongfei Fu\corref{Fu}}\ead{fhf@ouc.edu.cn}

  \address[OUC]{School of Mathematical Sciences, Ocean University of China, Qingdao 266100, P.R. China}
  \address[LAB]{Laboratory of Marine Mathematics, Ocean University of China, Qingdao 266100, P.R. China}
  
  \address[HENU]{School of Mathematics and Statistics, Henan University, Kaifeng 475004, P.R. China} 
  
  \address[CAM]{Center for Applied Mathematics of Henan Province, Henan University, Zhengzhou 450046, P.R. China} 

\cortext[Fu]{Corresponding author.}

\begin{abstract}
This paper considers a thermodynamically consistent, non-isothermal Cahn--Hilliard--Navier--Stokes system that couples the incompressible, variable-density Navier--Stokes equations, the convective phase-field Cahn--Hilliard equation, and the heat equation with diffusion and transport. This coupling leads to strong nonlinear interactions among the constituent physical fields. By combining the scalar auxiliary variable method and the ``zero-energy-contribution'' technique with a modified pressure-stabilization approach, this paper proposes an efficient second-order-in-time finite element scheme for the coupled system, which enables practical decoupling of the multi-physics fields in computation. The resulting scheme is linear and decoupled, second-order accurate in time, and provably unconditionally energy stable. Moreover, the efficient implementation and unique solvability of the proposed scheme are discussed in detail, showing that the scheme is computationally efficient and straightforward to implement. Representative numerical examples in two and three space dimensions validate the accuracy, energy stability, and practical reliability of the proposed method, demonstrating its capability to simulate complex thermal-driven interface dynamics in variable-density settings.
\end{abstract}


\end{frontmatter}

\section{Introduction}
Incompressible two-phase flows arise in numerous scientific and engineering applications. Among existing modeling approaches, the diffuse-interface (i.e., phase-field) method has emerged as a premier framework for simulating multiphase flow dynamics, as it replaces sharp interfaces with thin transition layers and naturally handles complex topological changes without explicit interface tracking \cite{ARFM_1998_Anderson,JFM_2004_Yue}. In the classical isothermal setting, a standard phase-field model is formulated by combining the incompressible Navier--Stokes equations for the fluid velocity with a Cahn--Hilliard equation that describes the phase variable across the diffuse interface between the two fluids, yielding the well-known Cahn--Hilliard--Navier--Stokes (CHNS) system \cite{SINUM_2006_Feng, SIMA_2019_Giorgini}. However, many realistic physical processes involve significant thermal effects, and the temperature variations strongly influence interfacial dynamics and fluid motion. The non-isothermal Cahn--Hilliard--Navier--Stokes (Ni-CHNS) system which incorporates thermal effects into the isothermal phase-field framework, has attracted considerable attention for modeling phenomena ranging from heat transfer in two-phase flows to thermally driven interfacial dynamics. The modeling and numerical simulation of the Ni-CHNS system have therefore been the subject of numerous theoretical and computational studies \cite{PNP_2006_Fabrizio,CCP_2009_Sun,JFM_2015_Guo,CMAME_2016_Boldrini}.

Over the past few decades, considerable effort has been devoted to developing thermodynamically consistent models and energy-stable numerical schemes for isothermal CHNS systems. In general, constructing linear, decoupled, and unconditionally energy-stable schemes for CHNS models poses three main numerical challenges: (i) the strong nonlinearities in the chemical potential and the momentum equation; (ii) the multi-physics coupling between the phase field and the velocity field; and (iii) the coupling between the fluid velocity and pressure in the momentum equation. For density-matched CHNS systems, a variety of representative algorithms have been established by combining different discretization strategies. For instance, Shen and Yang \cite{SIAM_2015_Shen} constructed two classes of decoupled, unconditionally energy-stable schemes by combining convex splitting \cite{MRS_1998_Eyre} and stabilization \cite{DCDS_2010_Shen,SIAM_2006_Xu} techniques with pressure-correction projection methods \cite{MOC_1968_Chorin,IJNMF_1996_Timmermans,CMAME_2006_Guermond}. Based on the ``zero-energy-contribution'' (ZEC) property \cite{IJNME_2021_Yang,CMAME_2021_Yang}, the
scalar auxiliary variable (SAV) approach
\cite{JCP_2018_Shen,SINUM_2018_Shen}, and the projection method, Yang \cite{SISC_2021_Yang} proposed a linear, fully decoupled, second-order, unconditionally energy-stable scheme for a binary fluid--surfactant phase-field model. Recently, to avoid artificial boundary conditions and improve temporal accuracy, Kuang et al. \cite{JCP_2026_Kuang,M2AN_2026_Kuang}  respectively combined the multiple scalar auxiliary variable (MSAV) approach \cite{M3AS_2022_Li} with the Gauge--Uzawa method \cite{JCP_2007_Pyo,JCP_2017_Wu} and the SAV-ZEC approach with the incremental viscosity splitting (IVS) method \cite{MOC_1981_Beale}.  Both approaches yield linear, decoupled, mass-conserving, and unconditionally energy-stable schemes that are first- and second-order accurate in time for the CHNS system. 

Additional numerical challenges arise for flows with unmatched densities, as in the thermodynamically consistent model of Abels, Garcke, and Gr{\"u}n \cite{MMMAS_2012_Abels}. In particular,
the density-weighted kinetic energy and the additional mass flux
induced by phase diffusion require a consistent discretization
of the inertial and convective terms in order to preserve the energy
balance. Moreover, conventional projection methods generally lead to a pressure equation with variable coefficients
\cite{JCP_2000_Guermond}. To circumvent this bottleneck and obtain constant-coefficient pressure updates, the pressure-stabilization technique \cite{SINUM_1995_Shen,JCP_2009_Guermond} and the artificial compressibility method \cite{JCP_1997_Chorin,JHDE_2006_Donatelli} have been widely explored. For example, Chen and Yang \cite{M2AN_2021_Chen,SCM_2022_Chen} combined Strang operator splitting and the ZEC technique with the pressure-stabilization method to construct linear, decoupled, and unconditionally energy-stable schemes. Within the MSAV framework, Wang et al. \cite{JCP_2024_Wang} developed two decoupled, linear, second-order-in-time finite element schemes based on the saddle-point formulation and the artificial compressibility method, respectively. Zhang et al. \cite{JCP_2025_Zhang} further developed a second-order, fully decoupled, and unconditionally energy-stable scheme based on the decoupling constant SAV approach. For the CHNS model with a logarithmic Flory--Huggins potential, optimal convergence rates for a fully decoupled finite difference scheme were established in \cite{MOC_2025_Chen}.

However, when thermal effects are incorporated into the CHNS framework, the strong nonlinear couplings among temperature, phase field, and hydrodynamics give rise to new challenges beyond those of the isothermal setting. In particular, temperature variations alter the free-energy and generate additional thermal stresses, such as thermocapillary forces along the diffuse interface, while convective heat transfer further couples the velocity and temperature fields. To handle complex multiphase flow systems with heat transfer, various numerical methods have been developed. In the Boussinesq setting, Chen et al. developed energy-stable decoupled schemes for the Cahn--Hilliard--Navier--Stokes--Darcy--Boussinesq system to study thermal convection in a fluid layer overlying a porous medium \cite{JSC_2020_Chen}. Xia et al. \cite{CMA_2022_Xia} proposed an unconditionally energy-stable Crank--Nicolson projection method for a one-way coupled Navier--Stokes--Cahn--Hilliard--heat-transfer system. For a thermodynamically consistent Ni-CHNS system formulated in terms of inverse temperature and internal energy, a structure-preserving fully discrete finite element scheme based on convex-concave splitting was developed in \cite{PAMM_2024_Brunk}; this scheme rigorously preserves discrete mass conservation, total energy conservation, and entropy production. More recently, Li et al. considered fluids with different viscosities and thermal diffusivities while retaining a constant reference density in the inertial term. Their fully discrete method combines invariant energy quadratization (IEQ), artificial compressibility, and stabilization to obtain linear, decoupled updates \cite{CMAME_2026_Li}. For fluids with different densities, Guo and Lin developed a thermodynamically consistent quasi-incompressible model that accommodates contrasts in density, viscosity, and thermal conductivity, and proposed a fully implicit backward Euler scheme \cite{JFM_2015_Guo}. In the context of large contrasts in thermophysical properties, Zheng et al. \cite{IJHMT_2015_Zheng} developed a decoupled splitting scheme with constant-coefficient matrices for a one-way coupled two-phase heat transfer system. In addition, Wang et al. \cite{JCP_2021_Wang} formulated a phase-field model for two-phase boiling heat transfer with phase change and extended a velocity-correction scheme to solve the non-solenoidal Navier--Stokes equations.

Despite the significant progress made by the aforementioned works, existing studies still involve trade-offs among temporal accuracy, computational efficiency, and the treatment of variable densities and viscosities. In particular, those schemes that require coupled nonlinear iterations can be computationally demanding, whereas first-order-in-time schemes often necessitate restrictive time steps to achieve a prescribed accuracy. Consequently, developing a linear, fully decoupled, and second-order accurate scheme that preserves a discrete energy dissipation law for variable-density Ni-CHNS flows remains a challenging topic. To bridge this gap, we aim to develop a linear, fully decoupled, and second-order accurate finite element scheme for the variable-density Ni-CHNS system by combining the SAV-ZEC approach with a modified pressure-stabilization method.
Our main contributions are threefold:
\begin{itemize}
    \item Thermodynamically consistent model with thermal expansion: We introduce a temperature-dependent perturbation into the momentum equation to account for thermal expansion effects, yielding a novel thermodynamically consistent non-isothermal Cahn–Hilliard–Navier–Stokes system, and derive the corresponding energy law. By introducing the temperature gradient as an auxiliary variable, we reformulate the nonlinear thermomechanical coupling terms in a form amenable to energy-stable discretization.
    
    \item Linear, fully decoupled, and efficient second-order scheme: We combine the SAV approach with the ZEC technique to linearize the nonlinear potential and decouple the phase field, velocity field, and temperature field. Furthermore, a modified pressure-stabilization method based on \cite{JCP_2024_Zhang} is employed to achieve energy-stable velocity--pressure decoupling. The resulting scheme requires, at each time step, only the solution of a sequence of linear elliptic subproblems and scalar algebraic equations, together with a constant-coefficient Poisson equation for the pressure update, which makes the scheme computationally efficient.
    
    \item Unconditional energy stability: To account for the density dependence of the kinetic energy, we reformulate the inertial terms in terms of the square root of the density and adopt a skew-symmetric formulation of the momentum transport operator. These reformulations, together with the SAV-ZEC approach, allow us to rigorously establish the unconditional energy stability of the proposed scheme with respect to a modified discrete energy in the absence of buoyancy.
\end{itemize}

The remainder of this paper is organized as follows. Section 2 introduces the variable-density Ni-CHNS model and establishes its continuous energy dissipation law. Section 3 presents an equivalent reformulation of the governing system together with the associated energy dissipation property; using the SAV-ZEC technique and a modified pressure-stabilization method, we then construct a fully discrete second-order-in-time finite element scheme and rigorously prove its unconditional energy stability. Section 4  reports a series of numerical experiments and simulations that validate the theoretical analysis and assess the performance of the proposed scheme. Finally, Section 5 summarizes the main results and concludes the paper.

\section{The mathematical model}

The Ni-CHNS system with variable density studied in this work targets a two-phase flow model with temperature coupling and thermal effects, capturing the intricate coupling among the phase field, the density field, the velocity--pressure fields, and the temperature field. This multi-physics coupled model extends the so-called thermodynamically consistent Abels--Garcke--Gr{\"u}n model \cite{MMMAS_2012_Abels} and is governed by the following system of equations:
\begin{subequations}\label{model:e1}
  \begin{align}
		&\phi_{t}+\bm{u}\cdot\nabla\phi =M\Delta\mu, &&\mathrm{in}~ \Omega_T, \label{model:e1a}\\
		&\mu=-\varepsilon^2\Delta\phi+f(\phi), &&\mathrm{in}~ \Omega_T, \label{model:e1b}\\
		&\rho(\phi) \bigl(\bm{u}_{t}+(\bm{u}\cdot\nabla)\bm{u}\bigr)+\bm{J}\cdot\nabla\bm{u}
        +\nabla p-\nabla\cdot(\nu(\phi)\mathbb{D}(\bm{u})) =\mu\nabla\phi+\bm{b}, &&\mathrm{in}~ \Omega_T, \label{model:e1c}\\
		&\nabla\cdot \bm{u} =0, &&\mathrm{in}~ \Omega_T, \label{model:e1d}
  \end{align}
  \end{subequations}
where $\Omega_{T}=\Omega\times(0,T]$, with $\Omega$ a bounded domain in ${\mathbb{R}}^{d}~(d=2,3)$ and $T<\infty$ the final time.  

In \eqref{model:e1}, $\phi\in [-1,1]$ is the phase-field variable; $\mu$ is the chemical potential; $M$ denotes the mobility constant; 
$\varepsilon>0$ is capillary parameter controlling interface thickness; $f(\phi)=F'(\phi)$ with $F(\phi)=\frac{1}{4}(\phi^2-1)^2$ the nonlinear double-well potential;
$\bm{u}$ is the fluid velocity; $p$ is the pressure; and $\rho=\rho(\phi)$ and $\nu=\nu(\phi)$ denote the mean density and the mean dynamic viscosity coefficient, respectively, which obey the following explicit linear relations in the phase-field variable $\phi$:
\begin{equation}\label{model:e2}
\rho(\phi)=\frac{\phi}{2}(\rho_{1}-\rho_{2})+\frac{1}{2}(\rho_{1}+\rho_{2}), \quad\nu(\phi)=\frac{\phi}{2}(\nu_{1}-\nu_{2})+\frac{1}{2}(\nu_{1}+\nu_{2}), 
\end{equation}
where $\rho_{1},\rho_{2}$ and $\nu_{1}, \nu_{2}$ denote the specific densities and viscosities of the two fluids, respectively. $\mathbb{D}(\bm{u})=(\nabla\bm{u})^{\top}+\nabla\bm{u}$ represents the symmetrized gradient of the velocity, and the relative flux $\bm{J}=\bm{J}(\phi)$ is given by
\begin{equation}\label{model:e3}
	\bm{J}= \frac{\rho_{2}-\rho_{1}}{2}M\nabla\mu.
\end{equation}
In addition, $\bm{b}$ represents the total body force, which accounts for both buoyancy and thermomechanical effects, and is expressed as 
\begin{equation*}
\bm{b}=\rho\bm{g}(\theta-\bar{\theta}) -\lambda\nabla\cdot(\nabla\theta\otimes\nabla\theta),
\end{equation*}
where $\theta$ is the temperature, $\lambda>0$ is thermal expansion coefficient, $\bar{\theta}:=\frac{1}{|\Omega|}\int_{\Omega} \theta d \bm{x}$ is the mean value of $\theta$.
The term $\rho\bm{g}(\theta-\bar{\theta})$ denotes the buoyancy, and $-\lambda\nabla\cdot(\nabla\theta\otimes\nabla\theta)$ denotes a nonlinear thermal expansion force that gains significance in regions of steep temperature gradients \cite{PNP_2003_Liu,JMFM_2024_Rueda}.  Incorporating the heat transfer mechanisms of advection and conduction, the temperature field evolves according to the following advection-diffusion equation:
 \begin{equation}\label{model:e5}
 \theta_{t}+\bm{u}\cdot\nabla\theta =\kappa\Delta\theta,
 \end{equation}
where $\kappa>0$ denotes the heat conductivity.

The thermal stress term admits the following identity:
\begin{equation*}
\nabla\cdot(\nabla\theta\otimes\nabla\theta)=\Delta\theta\nabla \theta+\frac{1}{2}\nabla|\nabla\theta|^2,
\end{equation*}
which motivates the introduction of a modified pressure
\begin{equation*}
p^{*}=p+\frac{\lambda}{2}|\nabla\theta|^2,
\end{equation*}
thereby simplifying the momentum equation \eqref{model:e1c} in terms of the modified pressure $p^{*}$:
 \begin{equation}\label{model:e7}
\rho  \bigl(\bm{u}_{t}+(\bm{u}\cdot\nabla)\bm{u} \bigr)+\bm{J}\cdot\nabla\bm{u}
  +\nabla p^{*} -\nabla\cdot(\nu \mathbb{D}(\bm{u}))
  =\mu\nabla\phi+\rho\bm{g}(\theta-\bar{\theta})-\lambda\Delta\theta\nabla\theta.
\end{equation}

Now, collecting the above equations \eqref{model:e1a}, \eqref{model:e1b}, \eqref{model:e7}, \eqref{model:e1d} and \eqref{model:e5}, and retaining the notation $p$ for the modified pressure $p^{*}$, we derive the following unified Ni-CHNS system, which addresses the coupling among phase separation, hydrodynamic transport, and thermal effects:
\begin{subequations}\label{model:Ni-CHNS}
	\begin{align}
		&\phi_{t}+\bm{u}\cdot\nabla\phi =M\Delta\mu,&&\mathrm{in}~ \Omega_T,\label{model:Ni-CHNSa}\\
		&\mu=-\varepsilon^2\Delta\phi+f(\phi),&&\mathrm{in}~ \Omega_T,\label{model:Ni-CHNSb}\\
		&\rho  \bigl(\bm{u}_{t}+(\bm{u}\cdot\nabla)\bm{u}\bigr) +\bm{J}\cdot\nabla\bm{u}
        +\nabla p -\nabla\cdot(\nu \mathbb{D}(\bm{u}))
         =\mu\nabla\phi+\rho\bm{g}(\theta-\bar{\theta})-\lambda\Delta\theta\nabla\theta,&&\mathrm{in}~ \Omega_T,\label{model:Ni-CHNSd}\\
		&\nabla\cdot \bm{u} =0,&&\mathrm{in}~ \Omega_T,\label{model:Ni-CHNSe}\\
		&\theta_{t}+\bm{u}\cdot\nabla\theta =\kappa\Delta\theta,&&\mathrm{in}~ \Omega_T,\label{model:Ni-CHNSf}
	\end{align}
\end{subequations}
enclosed with the following initial and boundary conditions:
\begin{equation}\label{model:Ni-CHNS:IBc}
\begin{aligned}
	\phi|_{t=0}=\phi_{0},~
	\bm{u}|_{t=0}=\bm{u}_0,~\theta|_{t=0}=\theta_0, \\	
    \partial_{\bm{n}}\phi|_{\partial\Omega}
    =\partial_{\bm{n}}\mu|_{\partial\Omega} =\partial_{\bm{n}}\theta|_{\partial\Omega}=0,
    ~~\bm{u}|_{\partial\Omega}=\bm{0}, 
\end{aligned}
\end{equation}
where $\bm{n}$ denotes the unit outward normal vector of the boundary $\partial\Omega$.

We now establish the energy dissipation law for the Ni-CHNS system \eqref{model:Ni-CHNS}--\eqref{model:Ni-CHNS:IBc}, as stated in the following theorem.
\begin{theorem}\label{thm:continuous_energy}
In the absence of buoyancy effects, the system \eqref{model:Ni-CHNS}--\eqref{model:Ni-CHNS:IBc} satisfies the following energy dissipation law:
	\begin{align*}
		\frac{d}{dt}E(\bm{u},\phi,\theta)=-M\|\nabla\mu\|^2-\frac{1}{2}\|\sqrt\nu\mathbb{D}\bm{u}\|^2-\lambda\kappa\|\Delta\theta\|^2\le 0,
	\end{align*}
where the total energy is defined as
\begin{equation*}
	E(\bm{u},\phi,\theta)
    = \frac{\varepsilon^2}{2}\|\nabla\phi\|^{2} +(F(\phi),1)
      +\frac{1}{2}\|\sqrt\rho\bm{u}\|^2 +\frac{\lambda}{2}\|\nabla\theta\|^2.
\end{equation*}
\end{theorem}
\begin{proof} 
	Taking the $L^2$ inner product of \eqref{model:Ni-CHNSa} with $\mu$ and performing integration by parts, we obtain
	\begin{equation}\label{2.9}
		(\phi_t,\mu)+(\bm{u}\cdot\nabla\phi,\mu)+M\|\nabla\mu\|^2=0.
	\end{equation}
	Similarly, testing \eqref{model:Ni-CHNSb} with $-\phi_t$ and integrating by parts yields
	\begin{equation}\label{2.10}	
-(\mu,\phi_t)+\frac{\varepsilon^2}{2}\frac{d}{dt}\|\nabla\phi\|^{2}+\frac{d}{dt}(F(\phi),1)=0.
	\end{equation}
    
Next, combining \eqref{model:e1a} with the definition of $\rho(\phi)$ in \eqref{model:e2} and the expression for $\bm{J}$ in \eqref{model:e3} gives the local mass balance law
\begin{equation}\label{eq:mass_balance}
\rho_t + \nabla\cdot(\rho\bm{u}+\bm{J})=0.
\end{equation}    
Multiplying \eqref{eq:mass_balance} with $\frac{1}{2}\bm{u}$ yields
\begin{equation}\label{2.11}
	\frac{1}{2}\rho_t\bm{u} + \frac{1}{2} \nabla\cdot(\rho\bm{u}+\bm{J})\bm{u}=0. 
\end{equation}
Then, taking the $L^2$ inner product of \eqref{2.11} with $\bm{u}$, we derive
\begin{equation}\label{2.12}
	\frac{1}{2}(\rho_t,|\bm{u}|^2) + \frac{1}{2}(\nabla\cdot(\rho\bm{u} +\bm{J})\bm{u},\bm{u})=0.
\end{equation}

On the other hand, taking the $L^2$ inner product of \eqref{model:Ni-CHNSd} with $\bm{u}$ and using integration by parts together with the divergence-free condition \eqref{model:Ni-CHNSe}, we obtain
	\begin{equation}\label{2.13}
		(\rho\bm{u}_t,\bm{u}) 
        + ((\rho\bm{u} +\bm{J})\cdot\nabla)\bm{u},\bm{u}) 
        +\frac{1}{2}\|\sqrt{\nu(\phi)}\mathbb{D}\bm{u}\|^2-(\mu\nabla\phi,\bm{u})+\lambda(\Delta\theta\nabla\theta,\bm{u})=0.
	\end{equation}
    
   Finally, taking the $L^2$ inner product of \eqref{model:Ni-CHNSf} with $-\lambda\Delta\theta$, we obtain
	\begin{equation}\label{2.14}
		\frac{\lambda}{2}\frac{d}{dt}\|\nabla\theta\|^2-\lambda(\bm{u}\cdot\nabla\theta,\Delta\theta)+\lambda\kappa\|\Delta\theta\|^2=0.
	\end{equation}
	
    Noting that 
    \[
    \frac{1}{2}(\rho_t,|\bm{u}|^2) +(\rho\bm{u}_t,\bm{u}) =\frac{1}{2}\frac{d}{dt}\|\sqrt\rho\bm{u}\|^2,
    \]
    and summing \eqref{2.9}, \eqref{2.10}, \eqref{2.12}, \eqref{2.13} and \eqref{2.14}, we arrive at the energy dissipation law.
\end{proof}

\begin{remark}
	The energy dissipation law established in Theorem~\ref{thm:continuous_energy} rests on three fundamental identities:
	\begin{equation*}
		\begin{aligned}
		&(\bm{u}\cdot\nabla\phi,\mu)-(\mu\nabla\phi,\bm{u})=0,~\lambda(\Delta\theta\nabla\theta,\bm{u})-\lambda(\bm{u}\cdot\nabla\theta,\Delta\theta)=0,\\
		&((\rho\bm{u}+\bm{J})\cdot\nabla\bm{u}+\frac{1}{2}\nabla\cdot(\rho\bm{u}+\bm{J})\bm{u},\bm{u})=0.
	\end{aligned}
\end{equation*}
These vanishing terms make no contribution to the energy balance, a property commonly referred
to as the ``zero-energy-contribution" property in Refs. \cite{IJNME_2021_Yang,CMAME_2021_Yang}; it provides a rigorous mathematical foundation for developing efficient and stable numerical methods. Leveraging this ZEC property, decoupled schemes remain computationally tractable without sacrificing the physical fidelity of the energy dynamics, which makes them essential for simulating complex systems such as the Ni-CHNS model.
\end{remark}

\section{Numerical scheme}

\subsection{Equivalent reformulation}
To design an energy-stable, fully discrete scheme for the model system \eqref{model:Ni-CHNS}, we first introduce two auxiliary variables
\begin{align*}
	\eta=\sqrt{\rho},\quad\bm{\sigma}=\nabla\theta.
\end{align*}
Then, by adding \eqref{2.11} to \eqref{model:Ni-CHNSd} and using the identity $\Delta\theta\nabla \theta=(\nabla\cdot\bm{\sigma})\bm{\sigma}$, we rewrite the original equation \eqref{model:Ni-CHNSd} equivalently as
\begin{equation}\label{model:momentum:re}
  \begin{aligned}
 & \eta(\eta\bm{u})_{t}+(\rho\bm{u}+\bm{J})\cdot\nabla\bm{u}+\frac{1}{2}\nabla\cdot(\rho\bm{u}+\bm{J})\bm{u}
 +\nabla p -\nabla\cdot(\nu\mathbb{D}(\bm{u}))\\
  &\quad =\mu\nabla\phi+\rho\bm{g}(\theta-\bar{\theta})-\lambda(\nabla\cdot\bm{\sigma})\bm{\sigma},
  \end{aligned}
\end{equation}

Next, applying the gradient operator to \eqref{model:Ni-CHNSf} and using the identities $\nabla\times\bm{\sigma}=\nabla\times(\nabla\theta)=0$ and $\nabla(\nabla\cdot\bm{\sigma})-\nabla\times(\nabla\times\bm{\sigma})=\Delta\bm{\sigma}$, we reformulate \eqref{model:Ni-CHNSf} as
\begin{equation}\label{model:temperature:re}	
\bm\sigma_{t}+\nabla(\bm{u}\cdot\bm{\sigma})=\kappa\Delta\bm{\sigma}.
\end{equation}

Furthermore, define $E_1(\phi)=\int_{\Omega}F(\phi)d\bm{x}+C_0$, where the constant $C_0 \ge 0$ ensures the positivity of $E_1(\phi)$. We employ the SAV-ZEC approach to handle the nonlinear and coupling terms, together with a modified pressure-stabilization method to achieve velocity--pressure decoupling. To this end, we introduce two scalar auxiliary variables, $R(t)=U(t) \equiv \sqrt{E_1(\phi)}$ and $S(t)\equiv 1$, 
to reformulate the original system \eqref{model:Ni-CHNS}--\eqref{model:Ni-CHNS:IBc}  as
\begin{equation}\label{model:Ni-CHNS:SAV}
	\begin{aligned}
		&\phi_{t}+Q\bm{u}\cdot\nabla\phi =M\Delta\mu,\\
		&\mu=-\varepsilon^2\Delta\phi+Qf(\phi),\\
		&\eta(\eta\bm{u})_{t} + Q \bigl[(\rho\bm{u}+\bm{J})\cdot\nabla\bm{u} 
        +\frac{1}{2}\nabla\cdot(\rho\bm{u}+\bm{J})\bm{u} \bigr]
        + Q\nabla p- \nabla\cdot(\nu \mathbb{D}(\bm{u}))\\
		&\quad 
        = Q\mu\nabla\phi  
          +\rho\bm{g}(\theta-\bar{\theta})
          -\lambda Q(\nabla\cdot\bm{\sigma})\bm{\sigma},\\
		&S\nabla\cdot \bm{u} =0,\\		&\bm\sigma_{t}+Q\nabla(\bm{u}\cdot\bm{\sigma})=\kappa\Delta\bm{\sigma}, \\
		&R_t=\frac{1}{2U}\bigl[ \left(f(\phi), \phi_t \right)
           -(p,\nabla\cdot\bm{u})+\mathbb{I}_1+\mathbb{I}_2 + \mathbb{I}_3 \bigr], \\
		&S_t=(\nabla\cdot\bm{u},p), \\
		&-\Delta\theta+\nabla\cdot\bm{\sigma}=0, 
	\end{aligned}
\end{equation}
enclosed with the initial and boundary conditions
\begin{equation}\label{model:Ni-CHNS:SAV:IBc}
   \begin{aligned}
\phi|_{t=0}=\phi_{0},~	\bm{u}|_{t=0}=\bm{u}_0,
~\bm{\sigma}|_{t=0}=\nabla\theta_0,
~R|_{t=0}=\sqrt{E_1(\phi_{0})},
~S|_{t=0}=1,\\
~\partial_{\bm{n}}\phi|_{\partial\Omega}=\partial_{\bm{n}}\mu|_{\partial\Omega}=\partial_{\bm{n}}\theta|_{\partial\Omega}=0,~\bm{\sigma}\cdot\bm{n}|_{\partial\Omega}=0,~\bm{u}|_{\partial\Omega}=\bm{0}.
	\end{aligned}
    \end{equation}
Here $Q(t)=R(t)/U(t)=R(t)/\sqrt{E_1(\phi)}$ and
$$
 \mathbb{I}_1:=(\bm{u}\cdot\nabla\phi,\mu)-(\mu\nabla\phi,\bm{u}),
 $$
$$
  \mathbb{I}_2:=\lambda \bigl[((\nabla\cdot\bm{\sigma})\bm{\sigma},\bm{u})-   (\bm{u}\cdot\bm{\sigma},\nabla\cdot\bm{\sigma}) \bigr],
$$
$$
 \mathbb{I}_3:=\frac{1}{2}\bigl[((\rho\bm{u}+\bm{J})\cdot\nabla\bm{u},\bm{u})-((\rho\bm{u}+\bm{J})\cdot\nabla\bm{u},\bm{u}) \bigr].
 $$

\begin{remark} We remark that $Q\equiv 1$ in the continuous setting. Moreover, owing to the incompressible condition \eqref{model:Ni-CHNSe}, we clearly have $S_t=0$. Together with the initial condition $S|_{t=0}=1$, this yields the exact solution $S\equiv 1$ at the continuous level. Hence, the $Q$- and $S$-related terms in \eqref{model:Ni-CHNS:SAV} do not alter the nature of these equations at the continuous level. Note also that $(p,\nabla\cdot\bm{u})=\mathbb{I}_1=\mathbb{I}_2=\mathbb{I}_3 \equiv 0$. These vanishing terms ensure that there is no net change in the total energy even in the fully discrete setting. Such a ZEC approach is crucial for designing decoupled numerical schemes that maintain energy stability, as it effectively avoids the difficulties caused by the nonlinear couplings.	
\end{remark}

Next, we derive the weak formulation of the modified system \eqref{model:Ni-CHNS:SAV}--\eqref{model:Ni-CHNS:SAV:IBc}, which has been designed to be more algorithm-friendly. We introduce the following function spaces:
\begin{align*}
	& X:=H^1(\Omega),~~
	\bm{Y}:=\bm{H}_0^1(\Omega) = \{\bm{v}\in [H^1(\Omega)]^d
	:\bm{v}=\bm{0}~\text{on}~\partial\Omega\},\\
	& \bm{V}:=\bm{H}_{\bm{\sigma}}^1(\Omega)=\{\bm{\sigma}\in [H^1(\Omega)]^d:\bm{\sigma}\cdot\bm{n}=0~\text{on}~\partial\Omega\},\\ 
	& W:=L_0^2(\Omega)=\{q\in L^2(\Omega):\int_{\Omega}q~d\bm{x}=0\}.
\end{align*}
Then, the resulting weak formulation for the modified system \eqref{model:Ni-CHNS:SAV} is stated as follows: Find $(\phi,\mu,\bm{u},p,\bm{\sigma},\theta,R,S)\in X\times X\times\bm{Y}\times W\times\bm{V}\times X\times\mathbb{R}\times\mathbb{R}$ such that, for all $(\varphi,\zeta,\bm{v},q,\bm{\psi},z)\in X\times X\times\bm{Y}\times W\times\bm{V}\times X$, 
\begin{subequations}\label{Ni-CHNS:SAV:weak} 
	\begin{align}
		&(\phi_{t},\varphi)+Q(\bm{u}\cdot\nabla\phi,\varphi)+M(\nabla\mu,\nabla\varphi)=0,\label{Ni-CHNS:SAV:weaka}\\
		&-(\mu,\zeta)+\varepsilon^2(\nabla\phi,\nabla\zeta)+Q(f(\phi),\zeta)=0,\label{Ni-CHNS:SAV:weakb}\\
		& (\eta(\eta\bm{u})_{t},\bm{v}) 
        +\frac{1}{2}Q \bigl[ ((\rho\bm{u}+\bm{J})\cdot\nabla\bm{u},\bm{v})-((\rho\bm{u}+\bm{J})\cdot\nabla\bm{v},\bm{u}) \bigr]
        -Q(p,\nabla\cdot\bm{v})
        +\frac{1}{2}(\nu\mathbb{D}(\bm{u}),\mathbb{D}(\bm{v}))\label{Ni-CHNS:SAV:weakc}\\
		&\quad
        = Q(\mu\nabla\phi,\bm{v})
        + (\rho\bm{g}(\theta-\bar{\theta}),\bm{v})
        -\lambda Q ((\nabla\cdot\bm{\sigma})\bm{\sigma},\bm{v}),\nonumber\\
		&S(\nabla\cdot\bm{u},q) =0,\label{Ni-CHNS:SAV:weakd}\\
		&(\bm{\sigma}_{t},\bm{\psi})-Q(\bm{u}\cdot\bm{\sigma},\nabla\cdot\bm{\psi}) +\kappa(\nabla\bm{\sigma},\nabla\bm{\psi})=0,\label{Ni-CHNS:SAV:weake}\\
		&R_t=\frac{1}{2U} \bigl[\left(f(\phi), \phi_t \right)
        -(p,\nabla\cdot\bm{u})+\mathbb{I}_1+\mathbb{I}_2 +\mathbb{I}_3 \bigr],\label{Ni-CHNS:SAV:weakf}\\
		&S_t=(\nabla\cdot\bm{u},p),\label{Ni-CHNS:SAV:weakg}\\
		&(\nabla\theta,\nabla z)-(\bm{\sigma},\nabla z)=0,\label{Ni-CHNS:SAV:weakh}
	\end{align}
\end{subequations}
enclosed with the initial and boundary conditions
\eqref{model:Ni-CHNS:SAV:IBc}.

As in Theorem~\ref{thm:continuous_energy}, we show that the equivalent Ni-CHNS system  \eqref{model:Ni-CHNS:SAV} adheres to the following energy dissipation law.
\begin{theorem}\label{thm:modified_continuous_energy}
	If the buoyancy is absent, the weak formulation \eqref{Ni-CHNS:SAV:weak} satisfies the following modified energy dissipation law
	\begin{equation*}
		\frac{d}{dt}E_{tot}(\bm{u},\phi,\bm{\sigma})=-M\|\nabla\mu\|^2-\frac{1}{2}\|\sqrt\nu\mathbb{D}(\bm{u})\|^2-\lambda\kappa\|\nabla\bm{\sigma}\|^2\le0,
	\end{equation*}
where the total energy is defined as
\begin{equation*}
	E_{tot}(\bm{u},\phi,\bm{\sigma}):=\frac{\varepsilon^2}{2}\|\nabla\phi\|^{2}+|R|^2+\frac{1}{2}\|\eta\bm{u}\|^2+\frac{\lambda}{2}\|\bm\sigma\|^2+\frac{1}{2}|S|^2.
\end{equation*}
\end{theorem}
\begin{proof}
	By taking $\varphi=\mu$ in \eqref{Ni-CHNS:SAV:weaka}, $\zeta=\phi_t$ in \eqref{Ni-CHNS:SAV:weakb}, $\bm{v}=\bm{u}$ in \eqref{Ni-CHNS:SAV:weakc}, $q=p$ in \eqref{Ni-CHNS:SAV:weakd}, and $\bm{\psi}=\lambda\bm{\sigma}$ in \eqref{Ni-CHNS:SAV:weake}, together with multiplying \eqref{Ni-CHNS:SAV:weakf} by $2R$ and \eqref{Ni-CHNS:SAV:weakg} by $S$, and canceling the terms that vanish, we obtain
\begin{equation}\label{3.11}
	\left\lbrace
	\begin{aligned}
		&(\phi_t,\mu)+Q(\bm{u}\cdot\nabla\phi,\mu)+M\|\nabla\mu\|^2=0,\\
		&-(\mu,\phi_{t})+\frac{\varepsilon^2}{2}\frac{d}{dt}\|\nabla\phi\|^{2}+Q\left(f(\phi), \phi_t \right)=0,\\
		&\frac{1}{2}\frac{d}{dt}\|\eta\bm{u}\|^{2}
          +\frac{1}{2}\|\sqrt\nu\mathbb{D}(\bm{u})\|^2
          =Q(\mu\nabla\phi,\bm{u}) -\lambda Q((\nabla\cdot\bm{\sigma})\bm{\sigma},\bm{u}),\\ 
		&\frac{\lambda}{2}\frac{d}{dt}\|\bm{\sigma}\|^{2}
        -\lambda Q(\bm{u}\cdot\bm{\sigma},\nabla\cdot\bm{\sigma})
          +\lambda\kappa\|\nabla\bm{\sigma}\|^2=0,\\
		&\frac{d}{dt}|R|^2=Q  \left(f(\phi), \phi_t \right),\\
		&\frac{1}{2}\frac{d}{dt} |S|^2=0.
	\end{aligned}\right.
\end{equation}	
Then, summing the results from \eqref{3.11}, we obtain the desired energy dissipation law.
\end{proof}

\subsection{Second-order fully decoupled FEM scheme}
Let $\mathcal{T}_h$ be a regular, quasi-uniform partitioning of $\Omega$ into disjoint open simplices $\{K\}$ (i.e., tetrahedrons in ${\mathbb{R}}^{3}$ or triangles in ${\mathbb{R}}^{2}$), with mesh size $h_K:=\mathrm{diam}(K)$ and $h:=\max_{K\in\mathcal{T}_h}h_K$, satisfying $\bar{\Omega}=\cup_{K\in\mathcal{T}_h}\bar{K}$. Define the finite element spaces $X_{h}\subset X$, $\bm{Y}_{h}\subset\bm{Y}$, $\bm{V}_{h}\subset\bm{V}$, and $W_{h}\subset W$ as follows:
\begin{align*}
&X_{h}=\{\phi_h\in C^{0}(\Omega)\cap X:\phi_h|_K\in \mathbb{P}_{r_1}(K)\},\\
&\bm{Y}_{h}=\{\bm{v}_h\in \bm{C}^{0}(\Omega)\cap \bm{Y}:~\bm{v}_h|_K\in [\mathbb{P}_{r_2}(K)]^{d}\},\\
&\bm{V}_h=\{\bm{\sigma}_h\in \bm{C}^{0}(\Omega)\cap\bm{V}:\bm{\sigma}_h|_K\in[\mathbb{P}_{r_3}(K)]^d\},\\
&W_{h}=\{q_h\in C^{0}(\Omega)\cap W:q_h|_K\in \mathbb{P}_{r_{2}-1}(K)\},
\end{align*}
where $\mathbb{P}_{r_i}(K)$ denotes the space of polynomials of degree less than or equal to $r_i$ defined on $K$. 

Let the time interval $[0,T]$ be uniformly partitioned into $N$ subintervals with time step $\tau=T/N$, and define the discrete time levels $t_n=n\tau$ for $n=0,1,2,\ldots,N$.
For convenience, we introduce the following second-order extrapolation notations for both scalar and vector fields:
\begin{equation*}
		\hat{v}_h^{n+1}:=2v_h^n-v_h^{n-1},~~\hat{\bm{v}}_h^{n+1}:=2\bm{v}_h^{n}-\bm{v}_h^{n-1},
\end{equation*}
which approximate the corresponding fields at $t_{n+1}$. Moreover, denote the first- and second-order backward differentiation formulas by
\begin{equation*}
 \partial_{\tau} v^{n+1}:=\frac{v^{n+1}-v^{n}}{\tau}, ~~ 
 \partial^2_{\tau} v^{n+1}:=\frac{3v^{n+1}-4v^{n}+v^{n-1}}{2\tau}.
\end{equation*}
Then, the second-order-in-time fully discrete FEM scheme reads as follows:

\textbf{Step 1}: Find $(\phi_{h}^{n+1},\mu_{h}^{n+1},\bm{u}_{h}^{n+1},\bm{\sigma}_{h}^{n+1})\in X_{h}\times X_{h}\times\bm{Y}_{h}\times\bm{V}_{h}$ for all $(\varphi_{h},\zeta_{h},\bm{v}_h,\bm{\psi}_{h})\in X_{h}\times X_{h}\times\bm{Y}_{h}\times\bm{V}_{h}$, such that
\begin{subequations}\label{Ni-CHNS:SAV:FEM}
	\begin{align}
    & (\partial^2_{\tau}\phi_{h}^{n+1},\varphi_{h})
          + M(\nabla\mu_h^{n+1},\nabla\varphi_h)+Q^{n+1}(\hat{\bm{u}}_{h}^{n+1}\cdot\nabla\hat{\phi}_h^{n+1},\varphi_h)=0,\label{Ni-CHNS:SAV:FEMa}\\
	& -(\mu_h^{n+1},\zeta_h)+\varepsilon^2(\nabla\phi_h^{n+1},\nabla\zeta_h)
       +Q^{n+1}(f(\hat{\phi}_h^{n+1}),\zeta_h)=0,\label{Ni-CHNS:SAV:FEMb}\\		
     &   (\hat{\eta}_{h}^{n+1}\partial^2_{\tau} (\hat{\eta}_{h}^{n+1}\bm{u}_{h}^{n+1}),\bm{v}_{h}) \nonumber\\    
        & \qquad 
        +\frac{1}{2}Q^{n+1} \bigl[((\hat{\rho}_h^{n+1}\hat{\bm{u}}_h^{n+1}+\hat{\bm{J}}_h^{n+1})\cdot\nabla\hat{\bm{u}}_h^{n+1},\bm{v}_h)-((\hat{\rho}_h^{n+1}\hat{\bm{u}}_h^{n+1}+\hat{\bm{J}}_h^{n+1})\cdot\nabla\bm{v}_h,\hat{\bm{u}}_h^{n+1})\bigr]\label{Ni-CHNS:SAV:FEMc}\\
		&\qquad
        -Q^{n+1}(p_h^{\sharp},\nabla\cdot\bm{v}_h)
        +\frac{1}{2}(\hat{\nu}_h^{n+1}\mathbb{D}(\bm{u}_h^{n+1}),\mathbb{D}(\bm{v}_h))\nonumber\\
		& \quad = Q^{n+1}(\hat{\mu}_h^{n+1}\nabla\hat{\phi}_h^{n+1},\bm{v}_h) 
           +(\hat{\rho}_h^{n+1}\bm{g}(\hat{\theta}_h^{n+1}-\bar{\hat{\theta}}_h^{n+1}),\bm{v}_h)
           - \lambda Q^{n+1} ((\nabla\cdot\hat{\bm{\sigma}}_h^{n+1})\hat{\bm\sigma}_h^{n+1},\bm{v}_h),\nonumber\\
        & (\partial^2_{\tau} \bm{\sigma}_{h}^{n+1}, \bm{\psi}_{h})       
        -Q^{n+1}(\hat{\bm{u}}_h^{n+1}\cdot\hat{\bm{\sigma}}_h^{n+1},\nabla\cdot\bm{\psi}_h)
        + \kappa(\nabla\bm{\sigma}_h^{n+1},\nabla\bm{\psi}_h)
        =0\label{Ni-CHNS:SAV:FEMd},
	\end{align}
\end{subequations}
where $Q^{n+1}:=R^{n+1}/\hat{U}^{n+1}$ with $\hat{U}^{n+1}:=\sqrt{E_1(\hat{\phi}_h^{n+1})}$, $\hat{\bm{J}}_h^{n+1}:=\frac{\rho_{2}-\rho_{1}}{2}M\nabla\hat{\mu}_h^{n+1}$ and $p_h^{\sharp}:=\frac{1}{3}(7p_h^n-5p_h^{n-1}+p_h^{n-2})$. \\

\textbf{Step 2}: Find the auxiliary variable $R^{n+1}\in \mathbb{R}$, such that
\begin{equation}\label{Ni-CHNS:SAV:FEMe}
    \begin{aligned}
        &\partial^2_{\tau} R^{n+1}
        =\frac{1}{2\hat{U}^{n+1}}\bigl[ \bigl(f(\hat{\phi}_h^{n+1}),\partial^2_{\tau}\phi_{h}^{n+1}\bigr)
        -(p_h^{\sharp},\nabla\cdot\bm{u}_h^{n+1})
        +\mathbb{I}_{1,h}^n+\mathbb{I}_{2,h}^n+\mathbb{I}_{3,h}^n\bigr],
    \end{aligned}
\end{equation}
where 
$$
  \mathbb{I}_{1,h}^n:=(\hat{\bm{u}}_{h}^{n+1}\cdot\nabla\hat{\phi}_h^{n+1},\mu_h^{n+1})-(\hat{\mu}_h^{n+1}\nabla\hat{\phi}_h^{n+1},\bm{u}_h^{n+1}),
$$
$$
\mathbb{I}_{2,h}^n:=\lambda\bigl[((\nabla\cdot\hat{\bm{\sigma}}_h^{n+1})\hat{\bm\sigma}_h^{n+1},\bm{u}_h^{n+1})-(\hat{\bm{u}}_h^{n+1}\cdot\hat{\bm{\sigma}}_h^{n+1},\nabla\cdot\bm{\sigma}_{h}^{n+1})\bigr],
$$
$$
\mathbb{I}_{3,h}^n:=\frac{1}{2}\bigl[((\hat{\rho}_h^{n+1}\hat{\bm{u}}_h^{n+1}+\hat{\bm{J}}_h^{n+1})\cdot\nabla\hat{\bm{u}}_h^{n+1},\bm{u}_h^{n+1})-((\hat{\rho}_h^{n+1}\hat{\bm{u}}_h^{n+1}+\hat{\bm{J}}_h^{n+1})\cdot\nabla\bm{u}_h^{n+1},\hat{\bm{u}}_h^{n+1})\bigr].
$$

\textbf{Step 3}: Find $p_h^{n+1}\in W_h$, such that
\begin{equation}\label{Ni-CHNS:SAV:FEMf}
	(\nabla(p_h^{n+1}-p_h^{n}),\nabla q_h)=-S^{n+1}\frac{3\varrho}{2\tau}(\nabla\cdot\bm{u}_h^{n+1},q_h),\quad q_h\in W_h,
\end{equation}
where $\varrho:=\frac{1}{2}\rho_{\min}$ and $\rho_{\min}:=\min\{\rho_1,\rho_2\}$.

\textbf{Step 4}: Find the auxiliary variable $S^{n+1}\in \mathbb{R}$, such that
\begin{equation}\label{Ni-CHNS:SAV:FEMg}
    \partial^2_{\tau} S^{n+1}=(\nabla\cdot\bm{u}_h^{n+1},p_h^{n+1}).
\end{equation}

\textbf{Step 5}:  Find $\theta_h^{n+1}\in X_{h}$, such that
\begin{equation}\label{Ni-CHNS:SAV:FEMh}
 (\nabla\theta_h^{n+1},\nabla z_h)-(\bm{\sigma}_h^{n+1},\nabla z_h)=0, \quad z_h\in X_{h}.   
\end{equation}

\begin{remark}\label{rem:positivity}
Since the discrete phase-field solution may exceed its physical bounds $[-1, 1]$, the physical bounds of the associated physical parameters such as $\eta$ and $\nu$ cannot be automatically guaranteed. To avoid numerical inconsistency caused by excursions of $\phi_h$, in practical simulations we introduce the cut-off function
	\begin{equation*}
		\mathcal C(s)=\max\{-1,\min\{1,s\}\},
	\end{equation*}
and define the physical density and viscosity as follows:
$$
\hat{\rho}_h^{n+1}
:=\frac{\rho_1-\rho_2}{2}\mathcal C(\hat{\phi}_h^{n+1})
+\frac{\rho_1+\rho_2}{2},
\quad
\hat{\eta}_h^{n+1}:=\sqrt{\hat{\rho}_h^{n+1}};\qquad
\hat{\nu}_h^{n+1}
:=\frac{\nu_1-\nu_2}{2}\mathcal C(\hat{\phi}_h^{n+1})
+\frac{\nu_1+\nu_2}{2}.
$$
Thus, both the density and viscosity remain bounded, as in their continuous analogs \eqref{model:e2}. The cut-off is applied only when evaluating these material coefficients; it does not replace the computed phase-field solution. However, developing a bound-preserving linear scheme that ensures the boundedness of the phase-field numerical solution remains an interesting and challenging topic.
\end{remark}

\begin{remark} To complete the time-stepping procedure for the updates of density, velocity, pressure, temperature, and auxiliary variables, given the initial values $\phi_{h}^{0}$, $\bm{u}_h^{0}$, $\bm{\sigma}_h^{0}$, $\theta_{h}^{0}$, $ p_h^{0}$, $R^{0}$ and $S^{0}$, we present a first-order start-up scheme for $n=0,1$ as follows:

\textbf{Step 1}: Find $(\phi_{h}^{n+1},\mu_{h}^{n+1},\bm{u}_{h}^{n+1},\bm{\sigma}_{h}^{n+1})\in X_{h}\times X_{h}\times\bm{Y}_{h}\times\bm{V}_{h}$ for all $(\varphi_{h},\zeta_{h},\bm{v}_h,\bm{\psi}_{h})\in X_{h}\times X_{h}\times\bm{Y}_{h}\times\bm{V}_{h}$, such that
\begin{subequations}\label{Startup_Step_1}
	\begin{align}
		& (\partial_{\tau}\phi_h^{n+1},\varphi_h)
           + M(\nabla\mu_h^{n+1},\nabla\varphi_h)
		    + Q^{n+1} (\bm{u}_h^n\cdot\nabla\phi_h^n,\varphi_h)=0,
             \label{Startup_Step_1a}\\
		&  -(\mu_h^{n+1},\zeta_h)
		    +\varepsilon^2(\nabla\phi_h^{n+1},\nabla\zeta_h)
		    +Q^{n+1}(f(\phi_h^n),\zeta_h)=0,
            \label{Startup_Step_1b}\\
		& (\hat{\eta}_h^{n+1}\partial_{\tau}(\hat{\eta}_h^{n+1}\bm{u}_h^{n+1}),\bm{v}_h) \nonumber\\
         & \qquad+ \frac{1}{2}Q^{n+1}\bigl[
		((\rho_h^n\bm{u}_h^n+\bm{J}_h^n)\cdot\nabla\bm{u}_h^n,
		\bm{v}_h)-((\rho_h^n\bm{u}_h^n+\bm{J}_h^n)\cdot\nabla\bm{v}_h,
		\bm{u}_h^n)\bigr]
		\label{Startup_Step_1c}\\
		&\qquad
        -Q^{n+1}(p_h^{\ast},\nabla\cdot\bm{v}_h)
        +\frac{1}{2}(\nu_h^n\mathbb{D}(\bm{u}_h^{n+1}),\mathbb{D}(\bm{v}_h))
        \nonumber\\
		&\quad = Q^{n+1}(\mu_h^n\nabla\phi_h^{n},\bm{v}_h)
        +(\rho_h^n(\theta_h^n-\bar\theta_h^n)\bm{g},\bm{v}_h)
         -\lambda Q^{n+1}
		((\nabla\cdot\bm{\sigma}_h^n)\bm{\sigma}_h^n,
		\bm{v}_h),\nonumber\\
		&
		(\partial_{\tau}\bm{\sigma}_h^{n+1},
		\bm{\psi}_h)-Q^{n+1}(\bm{u}_h^n\cdot\bm{\sigma}_h^n,
		\nabla\cdot\bm{\psi}_h)		+\kappa(\nabla\bm{\sigma}_h^{n+1},\nabla\bm{\psi}_h)=0,\label{Startup_Step_1d}
	\end{align}
    \end{subequations}
    where, for $n=0,1$, $Q^{n+1}:=R^{n+1}/U^{n}$ with $U^{n}:=\sqrt{E_1(\phi_h^{n})}$, and
\begin{equation*}
		\rho_h^{n}:=\frac{\rho_{1}-\rho_{2}}{2}\mathcal C(\phi_h^{n})+\frac{\rho_{1}+\rho_{2}}{2},\qquad     
       \nu_h^{n}:=\frac{\nu_{1}-\nu_{2}}{2}\mathcal C(\phi_h^{n})+\frac{\nu_{1}+\nu_{2}}{2},
\end{equation*} 
and
\begin{equation*}
 p_h^{\ast}=\left\{
\begin{aligned}
    & p_h^0,    && n=0,\\
    & 2p_h^1-p_h^{0}, && n=1,
\end{aligned}
\right. \qquad 
 \hat{\eta}_h^n=\left\{
\begin{aligned}
    & \sqrt{\rho_h^0}, && n=0,1,\\
    & \sqrt{2\rho_h^1-\rho_h^0}, && n=2.
\end{aligned}
\right.    
\end{equation*}

\textbf{Step 2}: Find $R^{n+1}\in \mathbb{R}$, such that
\begin{equation}\label{Startup_Step_R}
  \partial_{\tau}R^{n+1}=\frac{1}{2U^n}	\bigl[\bigl(f(\phi_h^n),\partial_{\tau}\phi_h^{n+1}\bigr)-(p_h^{\ast},\nabla\cdot\bm{u}_h^{n+1})+\mathbb{I}_{1,h}^n+\mathbb{I}_{2,h}^n+\mathbb{I}_{3,h}^n\bigr],\\  
\end{equation}
where
$$\mathbb{I}_{1,h}^n=(\bm{u}_h^n\cdot\nabla\phi_h^n,\mu_h^{n+1})-(\mu_h^n\nabla\phi_h^n,\bm{u}_h^{n+1}),
$$
$$\mathbb{I}_{2,h}^n=\lambda\bigl[
((\nabla\cdot\bm{\sigma}_h^n)\bm{\sigma}_h^n,\bm{u}_h^{n+1})
-(\bm{u}_h^n\cdot\bm{\sigma}_h^n,\nabla\cdot\bm{\sigma}_h^{n+1})\bigr],
$$
$$\mathbb{I}_{3,h}^n=\frac{1}{2}\bigl[((\rho_h^n\bm{u}_h^n+\bm{J}_h^n)\cdot\nabla\bm{u}_h^n,\bm{u}_h^{n+1})-((\rho_h^n\bm{u}_h^n+\bm{J}_h^n)\cdot\nabla\bm{u}_h^{n+1},\bm{u}_h^n)\bigr].
$$

\textbf{Step 3}: Find $p_h^{n+1} \in W_h$ such that
	\begin{equation}\label{Startup_Step_p}
		(\nabla(p_h^{n+1}-p_h^n),\nabla q_h)
		=-S^{n+1}\frac{\varrho}{\tau}
		(\nabla\cdot\bm{u}_h^{n+1},q_h),\quad q_h\in W_h.
        \end{equation}

\textbf{Step 4}: Find the auxiliary variable $S^{n+1} \in \mathbb R$ such that
        \begin{equation}\label{Startup_Step_S}
        \partial_{\tau}S^{n+1}=(\nabla\cdot\bm{u}_h^{n+1},p_h^{n+1}).
    \end{equation}

\textbf{Step 5}:  Find $\theta_h^{n+1}\in X_{h}$, such that
\begin{equation}\label{Startup_Step_1f}
 (\nabla\theta_h^{n+1},\nabla z_h)-(\bm{\sigma}_h^{n+1},\nabla z_h)=0,\quad z_h\in X_h.   
\end{equation}
\end{remark}

\subsection{Implementation of the scheme} 
It seems that the variables in the scheme \eqref{Ni-CHNS:SAV:FEM}--\eqref{Ni-CHNS:SAV:FEMh} are fully coupled through the nonlocal variables $Q$ and $S$. Indeed, in practical simulations, they can be solved in a decoupled manner via the following procedures:

\textbf{Step 1}: We decompose the phase-field solutions $\phi_h^{n+1}$ and $\mu_h^{n+1}$ into linear combinations of component solutions in terms of the auxiliary variable $Q^{n+1}$:
\begin{equation}\label{split:phase}
	\begin{aligned}
		&\phi_h^{n+1}:=\phi_{h1}^{n+1} + Q^{n+1} \phi_{h2}^{n+1},\quad	\mu_h^{n+1}:=\mu_{h1}^{n+1} + Q^{n+1} \mu_{h2}^{n+1}.
	\end{aligned}
\end{equation}
Substituting the decomposition \eqref{split:phase} into the governing equations \eqref{Ni-CHNS:SAV:FEMa}--\eqref{Ni-CHNS:SAV:FEMb} then yields two independent subsystems with respect to $\{\phi_{h1}^{n+1},\mu_{h1}^{n+1}\}\in X_h\times X_h$ and $\{\phi_{h2}^{n+1},\mu_{h2}^{n+1}\}\in X_h\times X_h$:
\begin{equation}\label{eqn:phi_1}
	\left\lbrace
	\begin{aligned}
		&\frac{3}{2\tau}(\phi_{h1}^{n+1},\varphi_{h})+M(\nabla\mu_{h1}^{n+1},\nabla\varphi_h)=\frac{1}{2\tau}(4\phi_{h}^{n}-\phi_{h}^{n-1},\varphi_{h}),\quad \varphi_{h}\in X_h,\\
		&(\mu_{h1}^{n+1},\zeta_h)-\varepsilon^2(\nabla\phi_{h1}^{n+1},\nabla\zeta_h)
        =0,	\quad \zeta_{h}\in X_h,	
	\end{aligned}\right.
\end{equation}
\begin{equation}\label{eqn:phi_2}
	\left\lbrace
	\begin{aligned}
		&\frac{3}{2\tau}(\phi_{h2}^{n+1},\varphi_{h})+M(\nabla\mu_{h2}^{n+1},\nabla\varphi_h)=-(\hat{\bm{u}}_{h}^{n+1}\cdot\nabla\hat{\phi}_h^{n+1},\varphi_h),\quad \varphi_{h}\in X_h,\\
		&(\mu_{h2}^{n+1},\zeta_h)-\varepsilon^2(\nabla\phi_{h2}^{n+1},\nabla\zeta_h)
        =(f(\hat{\phi}_h^{n+1}),\zeta_h),\quad \zeta_{h}\in X_h.		
	\end{aligned}\right.
\end{equation}

\textbf{Step 2}: We split the velocity field in terms of the auxiliary variable $Q^{n+1}$:
\begin{equation}\label{split:velocity}
	\bm{u}_{h}^{n+1}:=\bm{u}_{h1}^{n+1}+Q^{n+1}\bm{u}_{h2}^{n+1}.
\end{equation}
Substituting this decomposition into the momentum equation \eqref{Ni-CHNS:SAV:FEMc} similarly yields two decoupled linear elliptic subsystems with respect to $\bm{u}_{h1}^{n+1}\in\bm{Y}_h$ and $\bm{u}_{h2}^{n+1}\in\bm{Y}_h$:
\begin{equation}\label{eqn:u_1}
	\begin{aligned}
		&\frac{3}{2\tau}(\hat{\rho}_{h}^{n+1}\bm{u}_{h1}^{n+1},\bm{v}_{h})+\frac{1}{2}(\hat{\nu}_h^{n+1}\mathbb{D}(\bm{u}_{h1}^{n+1}),\mathbb{D}(\bm{v}_h))\\
        &\quad =\frac{1}{2\tau}(4\hat{\eta}_{h}^{n+1}\hat{\eta}_{h}^{n}\bm{u}_{h}^{n}-\hat{\eta}_{h}^{n+1}\hat{\eta}_{h}^{n-1}\bm{u}_{h}^{n-1},\bm{v}_{h})
        +(\hat{\rho}_h^{n+1}\bm{g}(\hat{\theta}_h^{n+1}-\bar{\hat{\theta}}_h^{n+1}),\bm{v}_h), \quad \bm{v}_h\in \bm{Y}_h,
    \end{aligned}
\end{equation}
\begin{equation}\label{eqn:u_2}
	\begin{aligned}
      &\frac{3}{2\tau}(\hat{\rho}_{h}^{n+1}\bm{u}_{h2}^{n+1},\bm{v}_{h})+\frac{1}{2}(\hat{\nu}_h^{n+1}\mathbb{D}(\bm{u}_{h2}^{n+1}),\mathbb{D}(\bm{v}_h))\\
        & \quad =-\frac{1}{2}\bigl[((\hat{\rho}_h^{n+1}\hat{\bm{u}}_h^{n+1}+\hat{\bm{J}}_h^{n+1})\cdot\nabla\hat{\bm{u}}_h^{n+1},\bm{v}_h)
        -((\hat{\rho}_h^{n+1}\hat{\bm{u}}_h^{n+1}+\hat{\bm{J}}_h^{n+1})\cdot\nabla\bm{v}_h,\hat{\bm{u}}_h^{n+1})\bigr]\\
        &\qquad 
        +(p_h^{\sharp},\nabla\cdot\bm{v}_h)
        + (\hat{\mu}_h^{n+1}\nabla\hat{\phi}_h^{n+1},\bm{v}_h)
        -\lambda((\nabla\cdot\hat{\bm{\sigma}}_h^{n+1})\hat{\bm\sigma}_h^{n+1},\bm{v}_h),\quad \bm{v}_h\in\bm{Y}_h.
        \end{aligned}
\end{equation}

\textbf{Step 3}: We decouple the temperature field in terms of the auxiliary variable $Q^{n+1}$:
\begin{equation}\label{split:temperature}  \bm{\sigma}_{h}^{n+1}:=\bm{\sigma}_{h1}^{n+1}+Q^{n+1}\bm{\sigma}_{h2}^{n+1}.	
\end{equation}
Substituting this decomposition into the temperature equation \eqref{Ni-CHNS:SAV:FEMd} gives two independent equations with respect to $\bm{\sigma}_{h1}^{n+1}\in\bm{V}_h$ and $\bm{\sigma}_{h2}^{n+1}\in\bm{V}_h$:	
\begin{equation}\label{eqn:sigma_1}
	\begin{aligned}
		&\frac{3}{2\tau}(\bm{\sigma}_{h1}^{n+1},\bm{\psi}_{h})+\kappa(\nabla\bm{\sigma}_{h1}^{n+1},\nabla\bm{\psi}_h)=\frac{1}{2\tau}(4\bm{\sigma}_{h}^{n}-\bm{\sigma}_{h}^{n-1},\bm{\psi}_{h}),\quad\bm{\psi}_{h}\in\bm{V}_h,
	\end{aligned}
\end{equation}
\begin{equation}\label{eqn:sigma_2}
	\begin{aligned}
		&\frac{3}{2\tau}(\bm{\sigma}_{h2}^{n+1},\bm{\psi}_{h})
		+\kappa(\nabla\bm{\sigma}_{h2}^{n+1},\nabla\bm{\psi}_h)=(\hat{\bm{u}}_h^{n+1}\cdot\hat{\bm{\sigma}}_h^{n+1},\nabla\cdot\bm{\psi}_h),\quad\bm{\psi}_{h}\in\bm{V}_h.		
	\end{aligned}
\end{equation}

\textbf{Step 4}: Once the components $\{\phi_{hi}^{n+1},\mu_{hi}^{n+1},\bm\sigma_{hi}^{n+1},\bm{u}_{hi}^{n+1} \}_{i=1}^{2}$ are known, we substitute the decompositions \eqref{split:phase}, \eqref{split:velocity}, and \eqref{split:temperature} into the auxiliary equation \eqref{Ni-CHNS:SAV:FEMe} to determine $Q^{n+1}$ via the following simple linear equation:
\begin{equation}\label{eqn:scalar_Q}
	AQ^{n+1}=B,
\end{equation}
where $A$ and $B$ are two constants defined as
\begin{equation*}
	\begin{aligned}
		A&:=\frac{3}{2}\hat{U}^{n+1}
        -\frac{\tau}{2 \hat{U}^{n+1}} \Bigl\{
        \frac{3}{2\tau}\bigl(f(\hat{\phi}_h^{n+1}),\phi_{h2}^{n+1}\bigr)
        + (\hat{\bm{u}}_{h}^{n+1}\cdot\nabla\hat{\phi}_h^{n+1},\mu_{h2}^{n+1})
        - (\hat{\mu}_h^{n+1}\nabla\hat{\phi}_h^{n+1},\bm{u}_{h2}^{n+1})\\	
        &\quad        +\lambda \bigl((\nabla\cdot\hat{\bm{\sigma}}_h^{n+1})\hat{\bm\sigma}_h^{n+1},\bm{u}_{h2}^{n+1}\bigr)
        -\lambda \bigl(\hat{\bm{u}}_h^{n+1}\cdot\hat{\bm{\sigma}}_h^{n+1},\nabla\cdot\bm{\sigma}_{h2}^{n+1}\bigr)
        -(p_h^{\sharp},\nabla\cdot\bm{u}_{h2}^{n+1})\\
		&\quad+\frac{1}{2} \bigl((\hat{\rho}_h^{n+1}\hat{\bm{u}}_h^{n+1}+\hat{\bm{J}}_h^{n+1})\cdot\nabla\hat{\bm{u}}_h^{n+1},\bm{u}_{h2}^{n+1}\bigr)
        - \frac{1}{2} \bigl((\hat{\rho}_h^{n+1}\hat{\bm{u}}_h^{n+1}+\hat{\bm{J}}_h^{n+1})\cdot\nabla\bm{u}_{h2}^{n+1},\hat{\bm{u}}_h^{n+1}\bigr)
        \Bigr\},\\
		B&:=\frac{1}{2}(4R^{n}-R^{n-1})
        +\frac{\tau}{2\hat{U}^{n+1}} \Bigl\{ 
        \Bigl(f(\hat{\phi}_h^{n+1}), \frac{3\phi_{h1}^{n+1}   -4\phi_h^{n}+\phi_h^{n-1}}{2\tau}\Bigr)
        +(\hat{\bm{u}}_{h}^{n+1}\cdot\nabla\hat{\phi}_h^{n+1},\mu_{h1}^{n+1})\\		      
        &\quad-(\hat{\mu}_h^{n+1}\nabla\hat{\phi}_h^{n+1},\bm{u}_{h1}^{n+1})
        +\lambda \bigl((\nabla\cdot\hat{\bm{\sigma}}_h^{n+1})\hat{\bm\sigma}_h^{n+1},\bm{u}_{h1}^{n+1}\bigr)
        -\lambda \bigl(\hat{\bm{u}}_h^{n+1}\cdot\hat{\bm{\sigma}}_h^{n+1},\nabla\cdot\bm{\sigma}_{h1}^{n+1}\bigr)\\
		&\quad-(p_h^{\sharp},\nabla\cdot\bm{u}_{h1}^{n+1})
        +\frac{1}{2} \bigl((\hat{\rho}_h^{n+1}\hat{\bm{u}}_h^{n+1}+\hat{\bm{J}}_h^{n+1})\cdot\nabla\hat{\bm{u}}_h^{n+1},\bm{u}_{h1}^{n+1}\bigr)\\
        & \quad -\frac{1}{2} \bigl((\hat{\rho}_h^{n+1}\hat{\bm{u}}_h^{n+1}+\hat{\bm{J}}_h^{n+1})\cdot\nabla\bm{u}_{h1}^{n+1},\hat{\bm{u}}_h^{n+1}\bigr)\Bigr\}.
	\end{aligned}
\end{equation*}
 Once $Q^{n+1}$ is obtained, we reconstruct $\phi_{h}^{n+1}, \mu_{h}^{n+1}, \bm{u}_{h}^{n+1}, \bm{\sigma}_{h}^{n+1}$ using \eqref{split:phase}, \eqref{split:velocity}, and \eqref{split:temperature}.

\textbf{Step 5}: To update the pressure $p_h^{n+1}$,  we rewrite it in a linear form with respect to $S^{n+1}$ as
\begin{equation}\label{split:pressure}
	p_h^{n+1}:=p_{h1}^{n+1}+S^{n+1}p_{h2}^{n+1}.
\end{equation}
Substituting this decomposition into the governing equation \eqref{Ni-CHNS:SAV:FEMf} then produces two decoupled linear elliptic subproblems:
\begin{equation}\label{eqn:p_1}
	\begin{aligned}
		&(\nabla p_{h1}^{n+1},\nabla q_h)=(\nabla p_h^{n},\nabla q_h),\quad q_h\in W_{h},
	\end{aligned}
\end{equation}
\begin{equation}\label{eqn:p_2}
	\begin{aligned}
		&(\nabla p_{h2}^{n+1},\nabla q_h)=-\frac{3\varrho}{2\tau}(\nabla\cdot\bm{u}_h^{n+1},q_h),\quad q_h\in W_{h}.		
	\end{aligned}
\end{equation}
Since $p_{h1}^{n+1},p_h^n\in W_h$, equation \eqref{eqn:p_1} directly implies $p_{h1}^{n+1}=p_h^n$. Hence, only one linear elliptic problem \eqref{eqn:p_2} needs to be solved per time level.

\textbf{Step 6}: Once $p_{h1}^{n+1},p_{h2}^{n+1}$ are determined, we update the auxiliary variable $S^{n+1}$ by rewriting equation \eqref{Ni-CHNS:SAV:FEMg} in the following form
\begin{equation}\label{eqn:scalar_S}
	 \Bigl(\frac{3}{2}- \tau \left(\nabla\cdot\bm{u}_h^{n+1},p_{h2}^{n+1}\right)\Bigr) S^{n+1}
    =\tau \left(\nabla\cdot\bm{u}_h^{n+1},p_{h1}^{n+1}\right)
      +\frac{1}{2}(4S^{n}-S^{n-1}).
\end{equation}
Once $S^{n+1}$ is available, $p_h^{n+1}$ is recovered from \eqref{split:pressure}.

\textbf{Step 7}:  Finally, we solve the temperature field $\theta_h^{n+1}$ through
\begin{equation}\label{eqn:theta}
 (\nabla\theta_h^{n+1},\nabla z_h)=(\bm{\sigma}_h^{n+1},\nabla z_h), \quad z_h\in X_{h}.   
\end{equation}

The unique solvability of the proposed second-order fully decoupled FEM scheme follows from the practical implementation procedure. Specifically, by the well-known Lax--Milgram lemma,  equations \eqref{eqn:phi_1}--\eqref{eqn:phi_2}, \eqref{eqn:u_1}--\eqref{eqn:u_2}, \eqref{eqn:sigma_1}--\eqref{eqn:sigma_2}, and \eqref{eqn:p_1}--\eqref{eqn:p_2} are all uniquely solvable. It remains to show the unique existence of the auxiliary variables $R^{n+1}$ (or $Q^{n+1}$) and $S^{n+1}$, which is presented as follows.
\begin{lemma}\label{lem:unique_Q} 
  There exists a unique solution $Q^{n+1}$ to the linear equation \eqref{eqn:scalar_Q}.
\end{lemma}  
\begin{proof}
    Selecting $\varphi_{h}=\tau\mu_{h2}^{n+1}$, $\zeta_h=\frac{3}{2}\phi_{h2}^{n+1}$ in \eqref{eqn:phi_2}, $\bm{v}_{h}=\tau\bm{u}_{h2}^{n+1}$ in \eqref{eqn:u_2}, and $\bm{\psi}_h=\lambda\tau\bm{\sigma}_{h2}^{n+1}$ in \eqref{eqn:sigma_2}, we derive
\begin{equation*}
	\left\lbrace
	\begin{aligned}
		&\frac{3}{2}(\phi_{h2}^{n+1},\mu_{h2}^{n+1})+M\tau(\nabla\mu_{h2}^{n+1},\nabla\mu_{h2}^{n+1})=-\tau(\hat{\bm{u}}_{h}^{n+1}\cdot\nabla\hat{\phi}_h^{n+1},\mu_{h2}^{n+1}),\\
		&\frac{3}{2}(\mu_{h2}^{n+1},\phi_{h2}^{n+1})=\frac{3}{2}\varepsilon^2(\nabla\phi_{h2}^{n+1},\nabla\phi_{h2}^{n+1})+\frac{3}{2}(f(\hat{\phi}_h^{n+1}),\phi_{h2}^{n+1}),\\
		&\frac{3}{2}\lambda(\bm{\sigma}_{h2}^{n+1},\bm{\sigma}_{h2}^{n+1})
		+\lambda\kappa\tau(\nabla\bm{\sigma}_{h2}^{n+1},\nabla\bm{\sigma}_{h2}^{n+1})=\lambda\tau(\hat{\bm{u}}_h^{n+1}\cdot\hat{\bm{\sigma}}_h^{n+1},\nabla\cdot\bm{\sigma}_{h2}^{n+1}),\\
		&\frac{3}{2}(\hat{\rho}_{h}^{n+1}\bm{u}_{h2}^{n+1},\bm{u}_{h2}^{n+1})+\frac{1}{2}\tau(\hat{\nu}_h^{n+1}\mathbb{D}(\bm{u}_{h2}^{n+1}),\mathbb{D}(\bm{u}_{h2}^{n+1}))\\
		&~=-\frac{\tau}{2}\bigl[((\hat{\rho}_h^{n+1}\hat{\bm{u}}_h^{n+1}+\hat{\bm{J}}_h^{n+1})\cdot\nabla\hat{\bm{u}}_h^{n+1},\bm{u}_{h2}^{n+1})-((\hat{\rho}_h^{n+1}\hat{\bm{u}}_h^{n+1}+\hat{\bm{J}}_h^{n+1})\cdot\nabla\bm{u}_{h2}^{n+1},\hat{\bm{u}}_h^{n+1})\bigr]\\
		&~\quad+\tau(\hat{\mu}_h^{n+1}\nabla\hat{\phi}_h^{n+1},\bm{u}_{h2}^{n+1})-\lambda\tau((\nabla\cdot\hat{\bm{\sigma}}_h^{n+1})\hat{\bm\sigma}_h^{n+1},\bm{u}_{h2}^{n+1})+\tau(p_h^{\sharp},\nabla\cdot\bm{u}_{h2}^{n+1}).		
	\end{aligned}\right.
\end{equation*}
As a result, the constant coefficient $A$ can be as
\begin{equation*}
	\begin{aligned}
		A&=\frac{3}{2}\hat{U}^{n+1}+\frac{1}{2\hat{U}^{n+1}}\Bigl[M\tau(\nabla\mu_{h2}^{n+1},\nabla\mu_{h2}^{n+1})+\frac{3}{2}\varepsilon^2(\nabla\phi_{h2}^{n+1},\nabla\phi_{h2}^{n+1})+\frac{3}{2}\lambda(\bm{\sigma}_{h2}^{n+1},\bm{\sigma}_{h2}^{n+1})\\
	&\quad		+\lambda\kappa\tau(\nabla\bm{\sigma}_{h2}^{n+1},\nabla\bm{\sigma}_{h2}^{n+1})+\frac{1}{2}\tau(\hat{\nu}_h^{n+1}\mathbb{D}(\bm{u}_{h2}^{n+1}),\mathbb{D}(\bm{u}_{h2}^{n+1}))+\frac{3}{2}(\hat{\rho}_{h}^{n+1}\bm{u}_{h2}^{n+1},\bm{u}_{h2}^{n+1})\Bigr]\\
    &=\frac{3}{2}\hat{U}^{n+1}+\frac{1}{2\hat{U}^{n+1}}
    \Bigl[M\tau(\nabla\mu_{h2}^{n+1},\nabla\mu_{h2}^{n+1})
    +\frac{3}{2}\varepsilon^2 \|\nabla\phi_{h2}^{n+1}\|^2
    +\frac{3}{2}\lambda \|\bm{\sigma}_{h2}^{n+1}\|^2\\
	&\quad		+\lambda\kappa\tau \|\nabla\bm{\sigma}_{h2}^{n+1}\|^2
    +\frac{1}{2}\tau (\hat{\nu}_h^{n+1}\mathbb{D}(\bm{u}_{h2}^{n+1}),\mathbb{D}(\bm{u}_{h2}^{n+1}))
    +\frac{3}{2}(\hat{\rho}_{h}^{n+1}\bm{u}_{h2}^{n+1},\bm{u}_{h2}^{n+1})\Bigr].
	\end{aligned}
\end{equation*}
Since $\hat{U}^{n+1}>0$, we have $A>0$, which implies that the linear system \eqref{eqn:scalar_Q} is uniquely solvable.  
\end{proof}

\begin{lemma} \label{lem:unique_S} 
  There exists a unique solution $S^{n+1}$ to the linear equation \eqref{eqn:scalar_S}.
\end{lemma}
\begin{proof}
    Taking $q_h=\tau p_{h2}^{n+1}$ in \eqref{eqn:p_2}, we obtain
\begin{equation*}
	\tau(\nabla p_{h2}^{n+1},\nabla p_{h2}^{n+1})=-\frac{3\varrho}{2}(\nabla\cdot\bm{u}_h^{n+1}, p_{h2}^{n+1}),		
\end{equation*}
which guarantees that the coefficient of \eqref{eqn:scalar_S} is strictly positive, i.e.,
\begin{equation*}
	\frac{3}{2}- \tau\left(\nabla\cdot\bm{u}_h^{n+1},p_{h2}^{n+1}\right)
    = \frac{3}{2}+\frac{2\tau^2}{3\varrho}\|\nabla p_{h2}^{n+1}\|^2>0.	
\end{equation*}
Therefore, this established condition ensures that \eqref{eqn:scalar_S} has a unique solution, which can be evaluated explicitly as
\begin{equation*}
	S^{n+1}=\frac{\tau(\nabla\cdot\bm{u}_h^{n+1},p_{h1}^{n+1})+\frac{1}{2}(4S^{n}-S^{n-1})}{\frac{3}{2}+\frac{2\tau^2}{3\varrho}\|\nabla p_{h2}^{n+1}\|^2}.
\end{equation*}   
The lemma is proved.
\end{proof}

\begin{remark} We note that, at each time level, the different physical fields including the phase field, the velocity field, and the temperature-gradient field in equations \eqref{eqn:phi_1}--\eqref{eqn:phi_2}, \eqref{eqn:u_1}--\eqref{eqn:u_2}, and \eqref{eqn:sigma_1}--\eqref{eqn:sigma_2} can be solved fully independently and hence in parallel. Moreover, each subproblem in these equations shares the same coefficient matrix, so that only one assembly is required per field and per time level; of course, the two subproblems in each physical field can also be solved in parallel. In particular, the pressure update requires only one Poisson solve (see \eqref{eqn:p_2}); meanwhile, the coefficient matrices for the temperature-gradient field, the pressure field, and the temperature field itself are all time-independent and thus need to be generated only once. Finally, the auxiliary variables $Q^{n+1}$ and $S^{n+1}$ are determined from  very simple linear algebraic equations, each involving only a single variable. Hence, the proposed scheme is computationally efficient and straightforward to implement.
\end{remark}

\subsection{Energy stability of the scheme} 
In this subsection, we establish a discrete energy stability result for the proposed second-order fully decoupled FEM scheme \eqref{Ni-CHNS:SAV:FEM}--\eqref{Ni-CHNS:SAV:FEMh}, analogous to Theorem~\ref{thm:modified_continuous_energy}.

\begin{theorem}\label{thm:discrete_energy} 
If buoyancy effects are neglected, then for every $n\ge2$, the proposed second-order fully decoupled FEM scheme \eqref{Ni-CHNS:SAV:FEM}--\eqref{Ni-CHNS:SAV:FEMh} satisfies the following discrete energy dissipation law:
	\begin{equation*} 
	E_{h}^{n+1}-E_{h}^{n}=-I_h^{n+1}\le0,
	\end{equation*}
	where the discrete total energy is defined as 
	\begin{equation*}\label{eq:BDF2_energy}
    \begin{aligned}	
		E_{h}^{n}
            &:=\frac{\varepsilon^2}{4} \bigl(\|\nabla\phi_{h}^{n}\|^{2}
            + \|\nabla (2\phi_{h}^{n}-\phi_{h}^{n-1})\|^{2}\bigr)
            + \frac{1}{2}\bigl(|R^{n}|^2+|2R^{n}-R^{n-1}|^2\bigr)\\
            &\qquad
            +\frac{1}{4}\bigl(\|\hat{\eta}_{h}^{n}\bm{u}_{h}^{n}\|^{2}
              + \|2\hat{\eta}_{h}^{n}\bm{u}_{h}^{n}-\hat{\eta}_{h}^{n-1}\bm{u}_{h}^{n-1}\|^{2}\bigr)
              +\frac{\lambda}{4} \bigl(\|\bm{\sigma}_h^{n}\|^2
                + \|2\bm{\sigma}_h^{n}-\bm{\sigma}_h^{n-1}\|^2\bigr)\\
            &\qquad +\frac{1}{4}\bigl(|S^{n}|^2+ |2S^{n}-S^{n-1}|^2\bigr)
            +\frac{\tau^2}{3\varrho}\|\nabla p_h^{n}\|^2,
           \end{aligned}	
	\end{equation*}
    and the dissipation is
    \begin{equation*}
		\begin{aligned}
    I_h^{n+1}&:=M\tau\|\nabla\mu_h^{n+1}\|^2
            +\frac{\tau}{2}\|\sqrt{\hat{\nu}_h^{n+1}}\mathbb{D}({\bm{u}}_h^{n+1})\|^2+\lambda\kappa\tau \|\nabla\bm{\sigma}_h^{n+1}\|^2\\
		&\qquad+\frac{\varepsilon^2}{4} \|\nabla (\phi_{h}^{n+1}-2\phi_{h}^{n}+\phi_{h}^{n-1})\|^{2}+\frac{1}{2}|R^{n+1}-2R^n+R^{n-1}|^2
            \\
		&\qquad+\frac{1}{4}\|\hat{\eta}_{h}^{n+1}\bm{u}_{h}^{n+1}-2\hat{\eta}_{h}^{n}\bm{u}_{h}^{n}+\hat{\eta}_{h}^{n-1}\bm{u}_{h}^{n-1}\|^{2} +\frac{\lambda}{4}\|\bm{\sigma}_h^{n+1}-2\bm{\sigma}_h^{n}+\bm{\sigma}_h^{n-1}\|^2\\
		&\qquad+\frac{1}{4}|S^{n+1}-2S^n+S^{n-1}|^2+\frac{\tau^2}{3\varrho}\|\nabla (p_h^{n+1}- p_h^{n})\|^2.
            \end{aligned}
	\end{equation*}
\end{theorem}
\begin{proof}
	First, taking $\varphi_{h}=2\tau\mu_{h}^{n+1}$ in \eqref{Ni-CHNS:SAV:FEMa} and $\zeta_{h}=3\phi_{h}^{n+1}-4\phi_{h}^{n}+\phi_{h}^{n-1}$ in \eqref{Ni-CHNS:SAV:FEMb}, and adding the two resulting equations, we obtain
    \begin{equation}\label{eq:energy_phi}
    \begin{aligned}
	   &\varepsilon^2 \left(\nabla\phi_h^{n+1}, \nabla(3\phi_{h}^{n+1}-4\phi_{h}^{n}+\phi_{h}^{n-1})\right)
     +2M\tau \bigl(\nabla\mu_h^{n+1},\nabla\mu_h^{n+1}\bigr)
     = -\mathbb{K}_1-\mathbb{K}_2,
     \end{aligned}
     \end{equation}
   where
   \[
   \mathbb{K}_1:=2\tau Q^{n+1}(\hat{\bm{u}}_{h}^{n+1}\cdot\nabla\hat{\phi}_h^{n+1},\mu_h^{n+1}), \quad 
     \mathbb{K}_2:=Q^{n+1}(f(\hat{\phi}_h^{n+1}),3\phi_{h}^{n+1}-4\phi_{h}^{n}+\phi_{h}^{n-1}).
   \]

    Second, taking $\bm{v}_{h}=2\tau\bm{u}_{h}^{n+1}$ in \eqref{Ni-CHNS:SAV:FEMc}, we obtain
\begin{equation}\label{eq:energy_u}
		\begin{aligned}
			&(\hat{\eta}_{h}^{n+1}(3\hat{\eta}_{h}^{n+1}\bm{u}_{h}^{n+1}-4\hat{\eta}_{h}^{n}\bm{u}_{h}^{n}+\hat{\eta}_{h}^{n-1}\bm{u}_{h}^{n-1}),\bm{u}_{h}^{n+1})+\tau(\hat{\nu}_h^{n+1}\mathbb{D}(\bm{u}_h^{n+1}),\mathbb{D}(\bm{u}_{h}^{n+1}))
            =-\sum_{\ell=3}^{7} \mathbb{K}_{\ell},
		\end{aligned}
	\end{equation}
 where
   \[
   \mathbb{K}_3:=\tau Q^{n+1}((\hat{\rho}_h^{n+1}\hat{\bm{u}}_h^{n+1}+\hat{\bm{J}}_h^{n+1})\cdot\nabla\hat{\bm{u}}_h^{n+1},\bm{u}_{h}^{n+1}), \]
   \[
    \mathbb{K}_4:=-\tau Q^{n+1}((\hat{\rho}_h^{n+1}\hat{\bm{u}}_h^{n+1}+\hat{\bm{J}}_h^{n+1})\cdot\nabla\bm{u}_{h}^{n+1},\hat{\bm{u}}_h^{n+1}),
   \] 
   \[
    \mathbb{K}_5:=-2\tau Q^{n+1}(\hat{\mu}_h^{n+1}\nabla\hat{\phi}_h^{n+1},\bm{u}_{h}^{n+1}), \quad 
    \mathbb{K}_6:=2\lambda\tau Q^{n+1}((\nabla\cdot\hat{\bm{\sigma}}_h^{n+1})\hat{\bm\sigma}_h^{n+1},\bm{u}_{h}^{n+1}),\]
    \[
    \mathbb{K}_7:=-2\tau Q^{n+1}(p_h^{\sharp},\nabla\cdot\bm{u}_{h}^{n+1}).
   \]

    Third, choosing $\bm{\psi}_{h}=2\lambda\tau\bm{\sigma}_{h}^{n+1}$ in \eqref{Ni-CHNS:SAV:FEMd}, we arrive at
   \begin{equation}\label{eq:energy_sigma}
     \lambda(3\bm{\sigma}_{h}^{n+1}- 4\bm{\sigma}_{h}^{n}+ \bm{\sigma}_{h}^{n-1},\bm{\sigma}_{h}^{n+1})
     +2\lambda\kappa \tau (\nabla\bm{\sigma}_h^{n+1},\nabla\bm{\sigma}_{h}^{n+1})
     =-\mathbb{K}_8,
   \end{equation}
where   
   \[
   \mathbb{K}_8:=-2\lambda\tau Q^{n+1}(\hat{\bm{u}}_h^{n+1}\cdot\hat{\bm{\sigma}}_h^{n+1},\nabla\cdot\bm{\sigma}_{h}^{n+1}).
   \]

    Fourth, multiplying \eqref{Ni-CHNS:SAV:FEMe} by $4\tau R^{n+1}$, we have
\begin{equation}\label{eq:energy_R}
	2(3R^{n+1}-4R^{n}+R^{n-1})R^{n+1}=\sum_{\ell=1}^{8} \mathbb{K}_{\ell}.
\end{equation}

Fifth, setting $q_h=\frac{4\tau^2}{3\varrho}p_h^{n+1}$ in \eqref{Ni-CHNS:SAV:FEMf} and multiplying \eqref{Ni-CHNS:SAV:FEMg} with $2\tau S^{n+1}$, and then adding the two resulting equations, the auxiliary variable-related velocity--pressure term cancels, yielding
\begin{equation}\label{eq:energy_S}
	(3S^{n+1}-4S^{n}+S^{n-1})S^{n+1}
    +\frac{4\tau^2}{3\varrho}(\nabla(p_h^{n+1}-p_h^{n}),\nabla p_h^{n+1})
    =0.
\end{equation}

Finally, summing \eqref{eq:energy_phi}--\eqref{eq:energy_S}, the terms $\mathbb{K}_1,\dots,\mathbb{K}_8$ cancel. Then, applying the identities
\begin{equation*}\label{id:SMDI}
	\begin{aligned}
            &2(a-b)a=|a|^2-|b|^2+|a-b|^2,\\
		&2(3a-4b+c)a=|a|^2-|b|^2+|2a-b|^2-|2b-c|^2+|a-2b+c|^2,
	\end{aligned}
\end{equation*}
to each BDF2 and Euler combination appearing in the summation equation,
we obtain the desired discrete energy stability.
\end{proof}

We also establish the initial energy stability for the startup scheme with $n=0,1$.
\begin{theorem}\label{thm:startup_stability} In the absence of buoyancy, the startup scheme \eqref{Startup_Step_1}--\eqref{Startup_Step_S} satisfies
\begin{equation*}
E_{h,BE}^{2}+I_{h,BE}^{2}\le E_{h,BE}^{1}\le E_{h,BE}^{0},
\end{equation*}
where the startup energy is defined, for $n=0,1,2$, as 
\begin{equation*}
E_{h,BE}^{n}:=\frac{\varepsilon^2}{2}\|\nabla\phi_{h}^{n}\|^{2}+\frac{1}{2}\|\hat{\eta}_{h}^{n}{\bm{u}}_h^{n}\|^2+\frac{\lambda}{2}\|\bm{\sigma}_h^{n}\|^2+|R^n|^2+\frac{1}{2}|S^n|^2+\frac{\tau^2}{2\varrho}\|\nabla p_{h}^{n}\|^{2},
\end{equation*}
and the startup dissipation for $n=0,1$ is
\begin{equation*}
    I_{h,BE}^{n+1}:=\frac{\varepsilon^2}{2}
	\|\nabla(\phi_h^{n+1}-\phi_h^{n})\|^2+\frac{1}{2}\|\hat{\eta}_{h}^{n+1}{\bm{u}}_h^{n+1}-\hat{\eta}_{h}^{n}{\bm{u}}_h^{n}\|^2+
		\frac{\lambda}{2}
		\|\bm{\sigma}_h^{n+1}-\bm{\sigma}_h^{n}\|^2
		+|R^{n+1}-R^{n}|^2
		+\frac{1}{2}|S^{n+1}-S^{n}|^2.	
\end{equation*}
\end{theorem}
\begin{proof} As in the proof of Theorem~\ref{thm:discrete_energy}, for $n=0,1$ we take
$\varphi_h=\tau\mu_h^{n+1}$ in \eqref{Startup_Step_1a},
$\zeta_h=\phi_h^{n+1}-\phi_h^n$ in \eqref{Startup_Step_1b},
$\bm{v}_h=\tau\bm{u}_h^{n+1}$ in \eqref{Startup_Step_1c},
$\bm{\psi}_h=\lambda\tau\bm{\sigma}_h^{n+1}$ in \eqref{Startup_Step_1d}, and
$q_h=\tau^2p_h^{n+1}/\varrho$ in \eqref{Startup_Step_p};
and then multiply \eqref{Startup_Step_R} by $2\tau R^{n+1}$ and
\eqref{Startup_Step_S} by $\tau S^{n+1}$. Combining the resulting equations
and applying the identity
$2(a-b,a)=|a|^2-|b|^2+|a-b|^2$ yields
\begin{align*}
	&\frac{\varepsilon^2}{2}(
	\|\nabla\phi_h^{n+1}\|^2-\|\nabla\phi_h^n\|^2
	+\|\nabla(\phi_h^{n+1}-\phi_h^n)\|^2)+\frac{1}{2}(
	\|\hat{\eta}_h^{n+1}\bm{u}_h^{n+1}\|^2-\|\hat{\eta}_h^{n}\bm{u}_h^n\|^2
	\\
	&\quad+\|\hat{\eta}_h^{n+1}\bm{u}_h^{n+1}-\hat{\eta}_h^{n}\bm{u}_h^n\|^2)+\frac{\lambda}{2}(
	\|\bm{\sigma}_h^{n+1}\|^2-\|\bm{\sigma}_h^n\|^2
	+\|\bm{\sigma}_h^{n+1}-\bm{\sigma}_h^n\|^2)+|R^{n+1}|^2-|R^n|^2\\
	&\quad+|R^{n+1}-R^n|^2+\frac{1}{2}(
	|S^{n+1}|^2-|S^n|^2+|S^{n+1}-S^n|^2)+\frac{\tau^2}{2\varrho}(
	\|\nabla p_h^{n+1}\|^2-\|\nabla p_h^n\|^2\\
	&\quad+\|\nabla(p_h^{n+1}-p_h^n)\|^2)+M\tau\|\nabla\mu_h^{n+1}\|^2
	+\frac{\tau}{2}\|\sqrt{\nu_h^n}\bm{D}(\bm{u}_h^{n+1})\|^2
	+\lambda\kappa\tau\|\nabla\bm{\sigma}_h^{n+1}\|^2=0,
\end{align*}
i.e.,
\begin{equation*}
	E_{h,BE}^{n+1} +I_{h,BE}^{n+1}
	 \le E_{h,BE}^{n}, \quad n=0,1.
\end{equation*}
This proves the conclusion.
\end{proof}

\begin{corollary} Note that the initial BDF2 energy defined in Theorem~\ref{thm:discrete_energy} can be bounded as
	\begin{align*}
		E_h^2&=\frac{\varepsilon^2}{4}(
		\|\nabla\phi_h^2\|^2+\|\nabla(2\phi_h^2-\phi_h^1)\|^2)+\frac{1}{4}(\|\hat{\eta}_h^2\bm{u}_h^2\|^2
		+\|2\hat{\eta}_h^2\bm{u}_h^2-\hat{\eta}_h^1\bm{u}_h^1\|^2)\\
		&\quad+\frac{\lambda}{4}(\|\bm{\sigma}_h^2\|^2
		+\|2\bm{\sigma}_h^2-\bm{\sigma}_h^1\|^2)
        +\frac{1}{2}(|R^2|^2+|2R^2-R^1|^2)
        +\frac{1}{4}(|S^2|^2+|2S^2-S^1|^2)        
		+\frac{\tau^2}{3\varrho}\|\nabla p_h^2\|^2\\
        &\le\frac{3\varepsilon^2}{4}
		\|\nabla\phi_h^2\|^2+\frac{\varepsilon^2}{2}\|\nabla(\phi_h^2-\phi_h^1)\|^2+\frac{3}{4}\|\hat{\eta}_h^2\bm{u}_h^2\|^2
		+\frac{1}{2}\|\hat{\eta}_h^2\bm{u}_h^2-\hat{\eta}_h^1\bm{u}_h^1\|^2+\frac{3\lambda}{4}\|\bm{\sigma}_h^2\|^2
		\\
		&\quad+\frac{\lambda}{2}\|\bm{\sigma}_h^2-\bm{\sigma}_h^1\|^2+\frac{3}{2}|R^2|^2+|R^2-R^1|^2+\frac{3}{4}|S^2|^2+\frac{1}{2}|S^2-S^1|^2
		+\frac{\tau^2}{3\varrho}\|\nabla p_h^2\|^2\\
        &\le\frac{3}{2} E_{h,BE}^{2}+I_{h,BE}^{2}\le\frac{3}{2} E_{h,BE}^{1},
	\end{align*}
    where the inequality $\|2a-b\|^2\le 2\|a\|^2+2\|a-b\|^2$ and Theorem~\ref{thm:startup_stability} have been applied. Combining this with the BDF2 energy law established in Theorem~\ref{thm:discrete_energy} directly implies that the full startup-BDF2 scheme is uniformly stable and satisfies
\begin{equation*}
      E_h^N\le E_h^{N-1}\le \cdots \le E_h^{2}\le \frac{3}{2}E_{h,BE}^{1}\le \frac{3}{2}E_{h,BE}^{0}.
\end{equation*}
\end{corollary}

\section{Numerical results}
In this section, we present several representative numerical experiments to
validate the accuracy, stability, and reliability of the proposed fully discrete FEM scheme for the Ni-CHNS system. For the spatial discretization, the standard Taylor--Hood $\mathbb{P}_2-\mathbb{P}_1$ finite elements are employed to approximate the velocity and pressure, while the phase-field variable $\phi$, the chemical potential $\mu$, the temperature $\theta$ and $\bm{\sigma}$ are discretized by continuous piecewise linear finite elements. All computations are performed using FreeFEM++ \cite{JNM_2012_Hecht}.

\subsection{Accuracy test} In this subsection, we verify the numerical accuracy of the proposed fully discrete FEM scheme using the following manufactured exact solutions:
\begin{equation*}
	\begin{aligned}
		&\phi(\bm{x},t)=0.5+0.25\cos(\pi x)\cos(\pi y)\cos(t),\
		\bm{u}(\bm{x},t)=\left(\begin{array}{l}
			\pi\sin^2(\pi x)\sin(2\pi y)\cos(t)\\
			-\pi\sin(2\pi x)\sin^2(\pi y)\cos(t)
		\end{array}\right),\\
		&p(\bm{x},t)=\cos(\pi x)\cos(\pi y)\cos(t),\
		\theta(\bm{x},t)=1.0+0.25\cos(\pi x)\cos(\pi y)e^{-t},
	\end{aligned}
\end{equation*}
on the space-time domain $\Omega_{T}=(0,1)^2 \times (0,1]$.
The model physical parameters are given as
\begin{equation*}	\rho_1=1,~\rho_2=0.1,~\nu_1=\nu_2=1,~\varepsilon=0.1,~\lambda=\kappa=M=1, ~\bm{g}=(0,1)^\top.	
\end{equation*}

\begin{figure}
	\centering
	\includegraphics[width=0.9\textwidth]{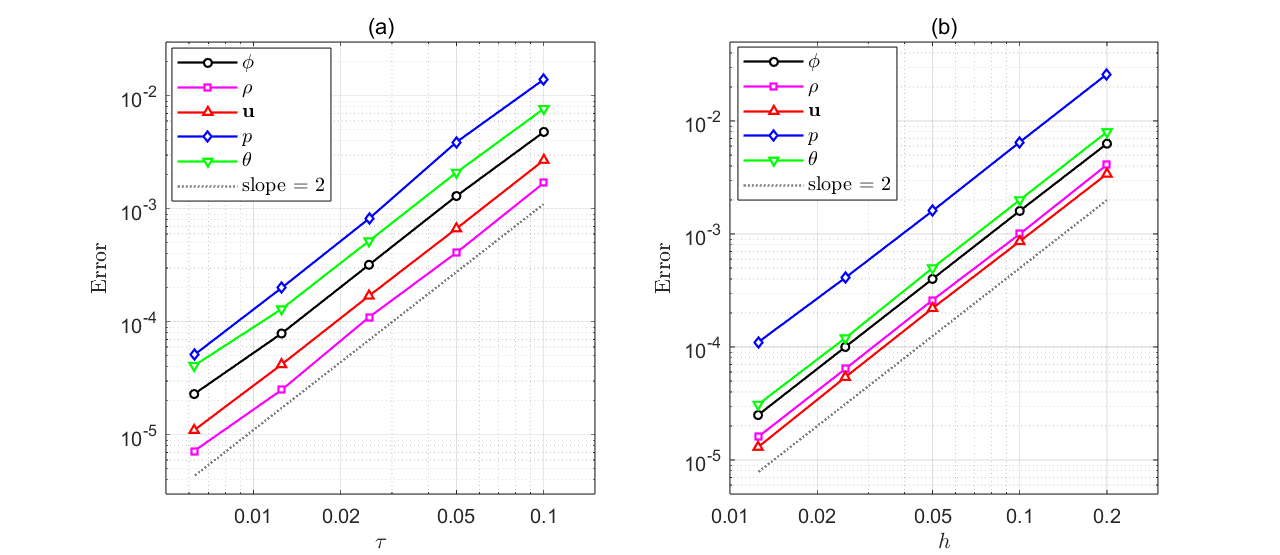}
	\caption{The $L^2$-norm errors: (a) temporal convergence; (b) spatial convergence.}
	\label{fig.accuracy}
\end{figure}

For the temporal accuracy test, we fix the spatial mesh size $h=1/200$ and
successively halve the time step, $\tau_\ell=0.1\times 2^{-\ell}$ for $\ell=0,1,\ldots,4$. For the spatial accuracy test, we fix the time step $\tau=10^{-3}$ and uniformly refine the spatial mesh, $h_\ell=0.2\times 2^{-\ell}$ for $\ell=0,1,\ldots,4$. Fig.~\ref{fig.accuracy} presents the $L^{2}$-norm errors for the phase-field variable $\phi$, the density $\rho$, the velocity $\bm{u}$, the pressure $p$, and the temperature $\theta$. As seen, the expected second-order accuracy in both time and space is confirmed.

\subsection{Stability test}
To validate the discrete energy dissipation law of the proposed scheme, we consider  the system with zero external forcing, i.e., $\bm{g}=\bm{0}$, and choose the following initial conditions
\[
\begin{aligned}
   &\phi_0(\bm{x})=0.5+0.1\cos(2\pi x)\cos(2\pi y), ~
   \bm{u}_0(\bm{x}) =0.1
      \begin{pmatrix}
           \sin^2(\pi x)\sin(2\pi y)\\
          -\sin(2\pi x)\sin^2(\pi y)
      \end{pmatrix},\\
   &\theta_0(\bm{x})=1.0+0.1\cos(2\pi x)\cos(2\pi y),
\end{aligned}
\]
on the space-time domain $\Omega_{T}=(0,1)^2 \times (0,1]$. Moreover, the model physical parameters are set as
 \begin{equation*}	\rho_1=1,~\rho_2=0.1,~\nu_1=\nu_2=0.1,~\varepsilon=0.1,~\lambda=0.08,~\kappa=0.1,~M=1.
\end{equation*}

\begin{figure}
	\centering
	\includegraphics[width=1.0\textwidth]{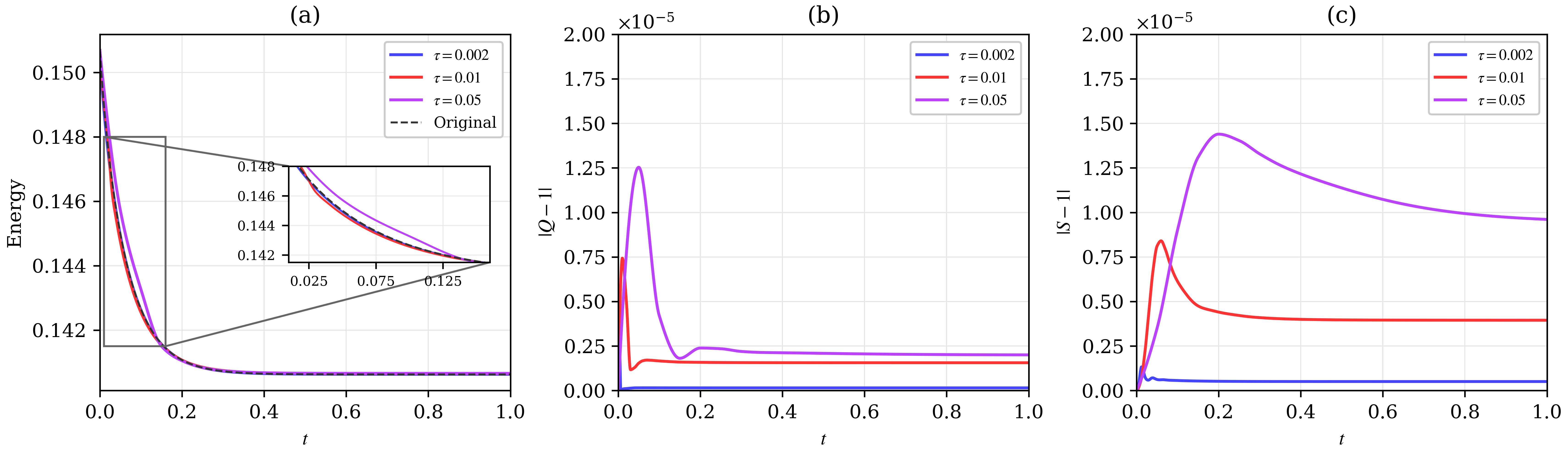}
	\caption{Time evolution of the discrete energy functional (left) and the auxiliary-variable errors $|Q-1|$ (middle) and $|S-1|$ (right).}
	\label{fig.energy}
\end{figure}

 In the simulation, we fix the spatial mesh size $h=0.02$ and choose three different time steps, $\tau=0.002$, $0.01$, and $0.05$. Fig. \ref{fig.energy}(a) shows the evolution of the discrete original energy and the discrete modified energy (after subtracting the constant contributions associated with the auxiliary variables). It is observed that the modified energy decreases monotonically for all three time steps and closely follows the decay of the original energy, in agreement with the  discrete energy dissipation law established in Theorems~\ref{thm:discrete_energy} and \ref{thm:startup_stability}. Moreover, Figs. \ref{fig.energy}(b) and \ref{fig.energy}(c) show the time evolution of the auxiliary-variable deviations $|Q-1|$ and $|S-1|$, respectively. For all tested cases, the maximum deviations of $|Q-1|$ and $|S-1|$ are of order $10^{-5}$, demonstrating that the auxiliary variables accurately approach their theoretical values.

\subsection{Phase-change behavior of a bubble under natural convection}
In this example, we numerically investigate the phase-change behavior of a bubble under natural convection and examine the effect of different
bottom temperatures on the phase-change process. The phase variable $\phi$ is initialized as
\begin{equation*}
    \phi_{0}(\bm{x})=\tanh \left( \frac{(x-1.0)^2+(y-0.15)^2-0.36^2}{\sqrt{2}\varepsilon} \right), \quad \text{in}~ \Omega=(0,2)\times (0,1),
\end{equation*}
and the initial conditions for $\bm{u}_{0}$ and $\theta_{0}$ are set to zero. The boundary conditions are prescribed as follows: no-flux conditions are imposed on all walls for the phase field and the chemical potential; no-slip conditions are imposed on all walls for the velocity; the bottom wall is maintained at a constant temperature
$\theta\in\{1,2,3\}$, the top wall is held at zero temperature,
and the vertical sidewalls are thermally insulated. The physical parameters of the model are chosen as
\[\rho_1=\nu_1=1,~ \rho_2=\nu_2=0.1,~ \varepsilon=0.01,~ \lambda=0.21,~ \kappa=M=1,~\bm{g}=(0,9.81)^\top.
\]

\begin{figure}[!t]
	\centering
	\includegraphics[width=1.0\textwidth]{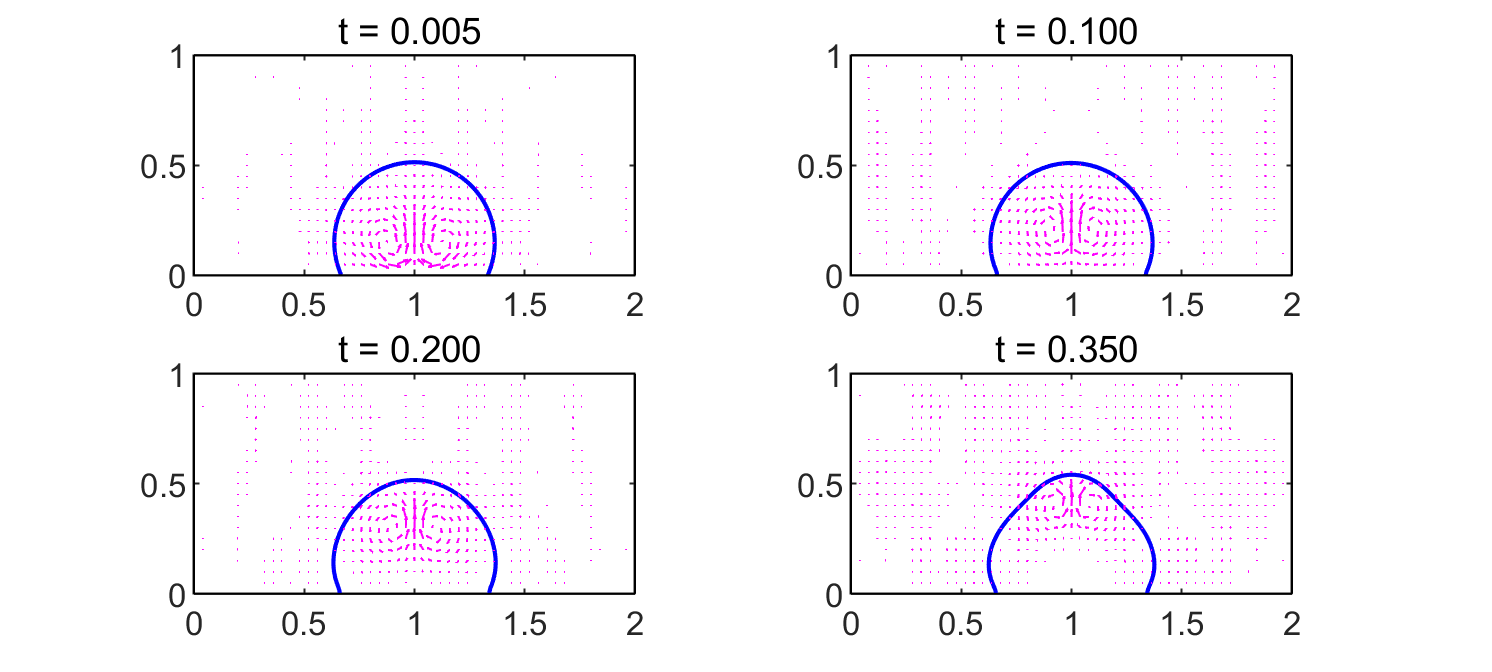}
    \setlength{\abovecaptionskip}{-0.6cm} 
	\setlength{\belowcaptionskip}{0.0cm}
	\caption{Snapshots of the velocity vectors and bubble interface under bottom-wall heating with $\theta=1$.}
	\label{fig.velocity11}
\end{figure}
\begin{figure}[!t]
	\centering
	\includegraphics[width=1.0\textwidth]{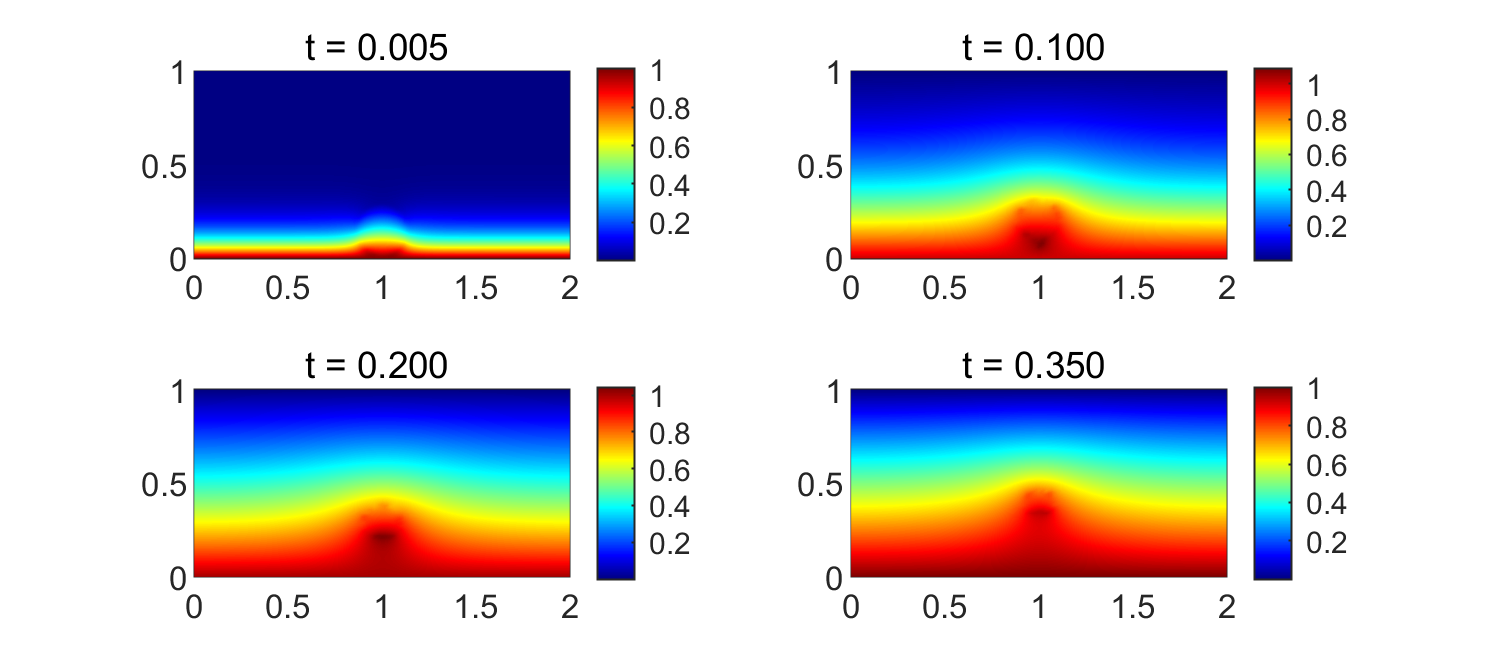}
        \setlength{\abovecaptionskip}{-0.6cm} 
	\setlength{\belowcaptionskip}{0.0cm}
	\caption{Snapshots of the temperature field $\theta$ under bottom-wall heating with $\theta=1$.}
	\label{fig.temperature11}
\end{figure}
\begin{figure}[!t]
	\centering
	\includegraphics[width=1.0\textwidth]{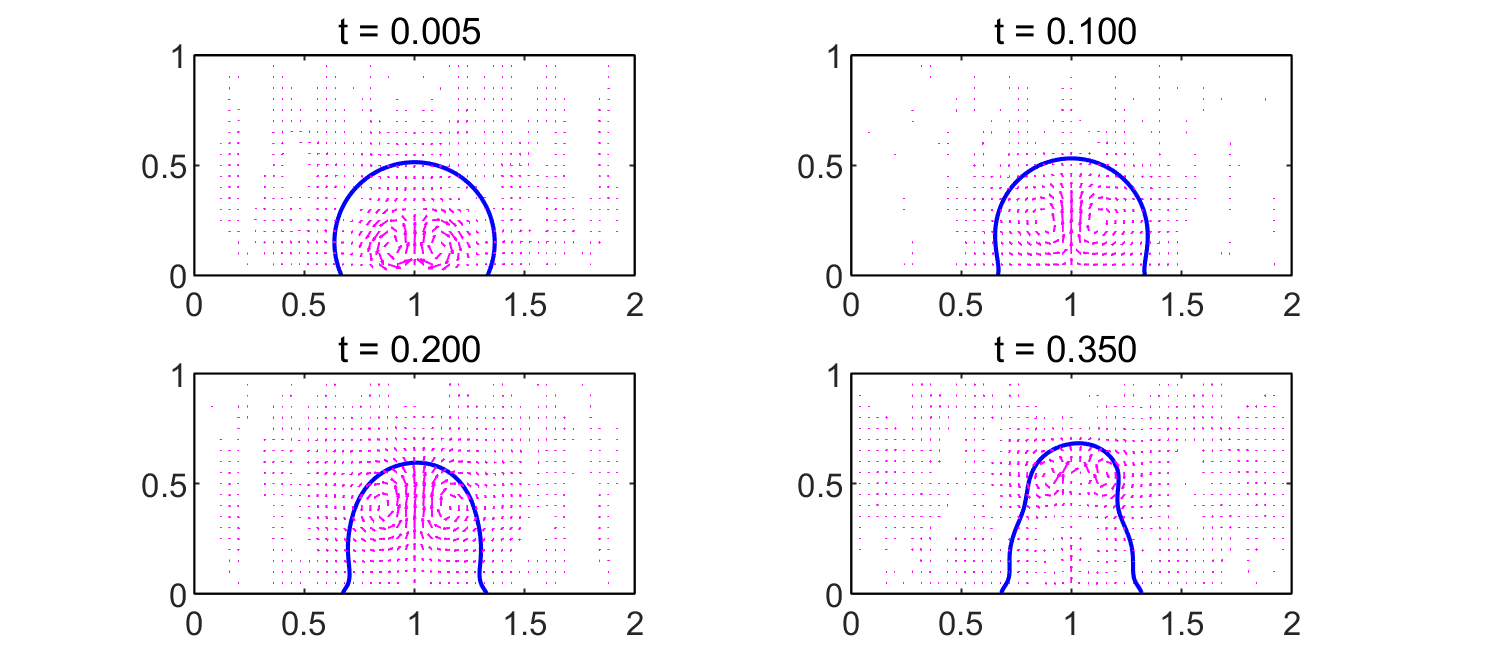}
    \setlength{\abovecaptionskip}{-0.6cm} 
	\setlength{\belowcaptionskip}{0.0cm}
	\caption{Snapshots of the velocity vectors and bubble interface under bottom-wall heating with $\theta=2$.}
	\label{fig.velocity12}
\end{figure}
\begin{figure}[!t]
	\centering
	\includegraphics[width=1.0\textwidth]{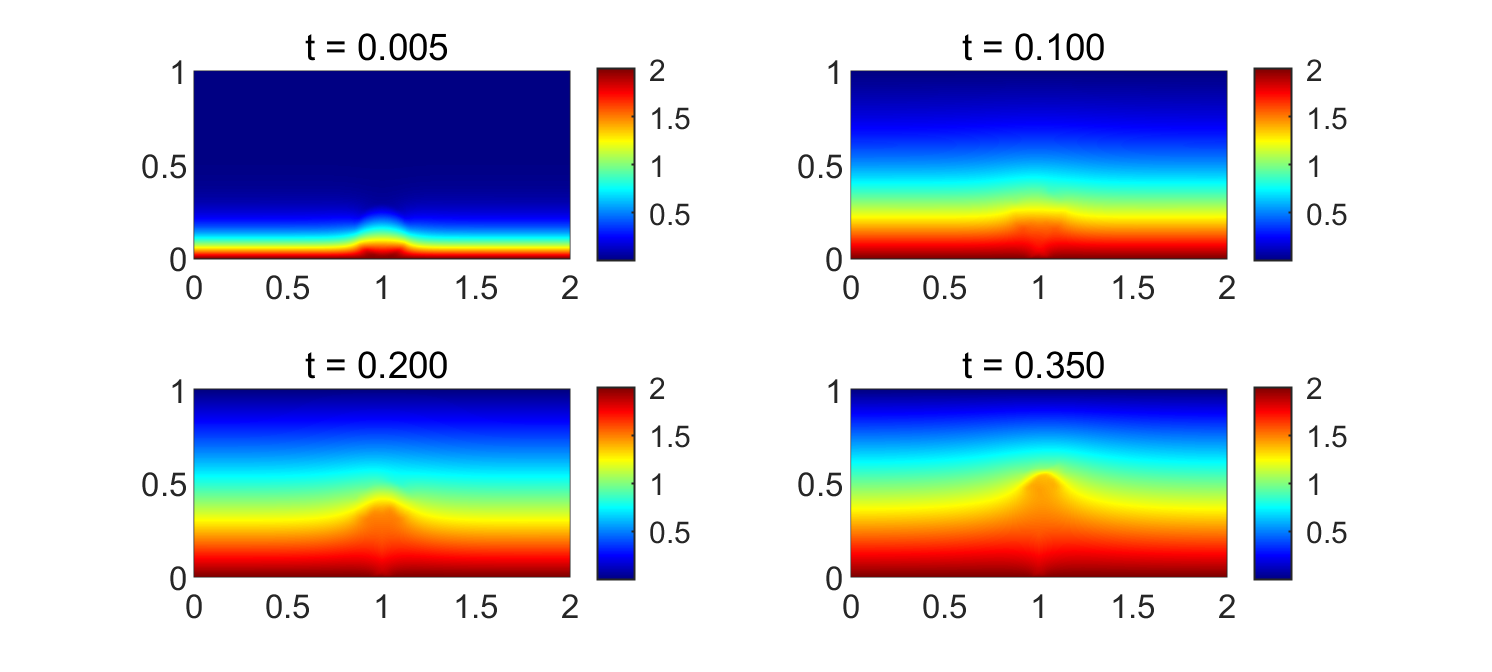}
    \setlength{\abovecaptionskip}{-0.6cm} 
	\setlength{\belowcaptionskip}{0.0cm}
	\caption{Snapshots of the temperature field $\theta$ under bottom-wall heating with $\theta=2$.}
	\label{fig.temperature12}
\end{figure}
\begin{figure}[!t]
	\centering
	\includegraphics[width=1.0\textwidth]{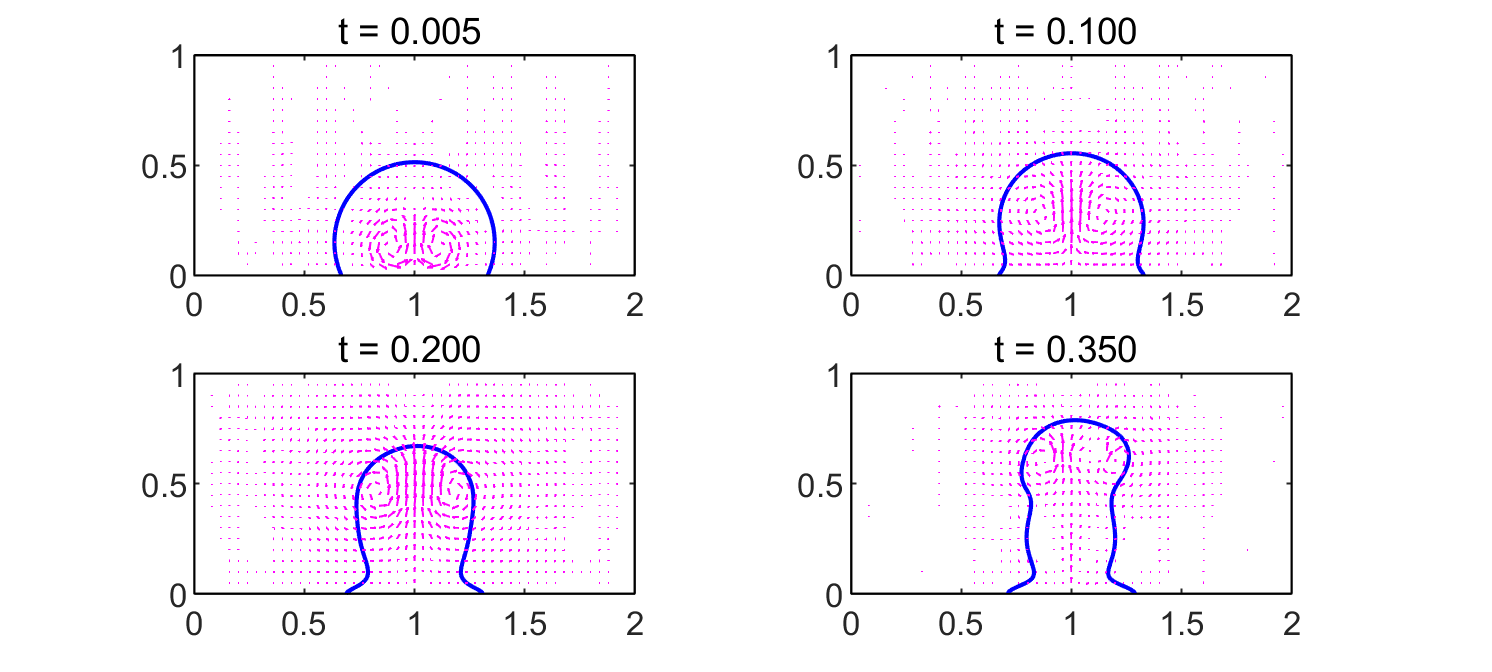}
        \setlength{\abovecaptionskip}{-0.6cm} 
	\setlength{\belowcaptionskip}{0.0cm}
	\caption{Snapshots of the velocity vectors and bubble interface under bottom-wall heating with $\theta=3$.}
	\label{fig.velocity13}
\end{figure}
\begin{figure}[!t]
	\centering
	\includegraphics[width=1.0\textwidth]{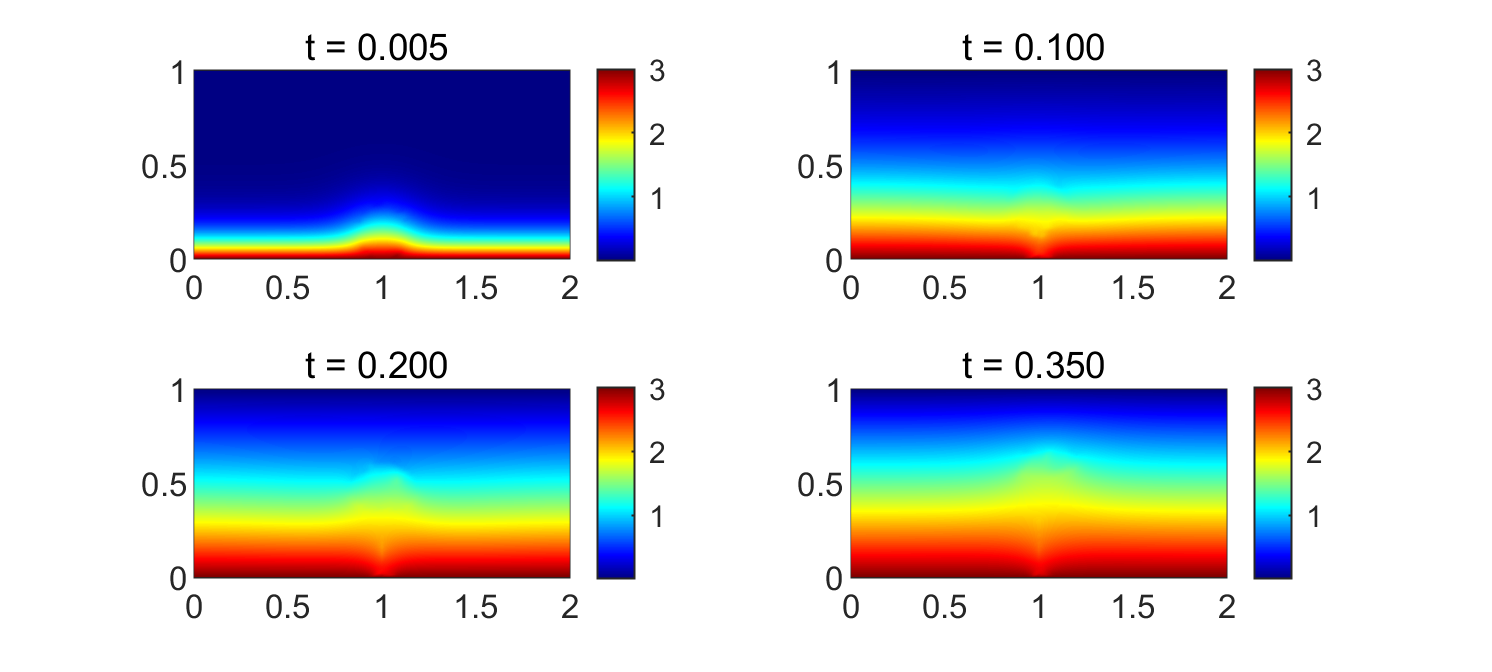}
        \setlength{\abovecaptionskip}{-0.6cm} 
	\setlength{\belowcaptionskip}{0.0cm}
	\caption{Snapshots of the temperature field $\theta$ under bottom-wall heating with $\theta=3$.}
	\label{fig.temperature13}
\end{figure}

In the simulation, we choose the mesh sizes $\tau=0.005$ and $h=0.02$.
Figs. \ref{fig.velocity11}--\ref{fig.temperature13} show the evolution of the velocity vectors, the bubble interface, and the temperature field under different bottom-wall heating conditions at selected times $t=0.005, 0.100,0.200, 0.350$. It can be observed that as the bottom-wall temperature increases, the flow intensifies and the bubble deformation becomes more pronounced. At $\theta=1$, the flow remains weak and the bubble deforms only slightly throughout the simulation (Figs.~ \ref{fig.velocity11} and \ref{fig.temperature11}). At $\theta=2$, the stronger flow is accompanied by a distinct thermal plume above the bubble, whose upper surface arches upward to form a mushroom-shaped cap (Figs. \ref{fig.velocity12} and \ref{fig.temperature12}). At $\theta=3$, the bubble develops a thumbtack-like profile with an elongated neck, while the flow pattern becomes more complex and the thermal plume extends across the domain (Figs. \ref{fig.velocity13} and \ref{fig.temperature13}).


Overall, increasing the heating intensity drives the bubble from slight deformation to mushroom-like shape and then to severely distorted forms. These results indicate that the heating intensity is a key parameter governing bubble deformation and flow intensity. The temperature field is examined simultaneously: the thermally driven flow redistributes heat within the domain, leading to a higher temperature inside the bubble than in the surrounding liquid.

\subsection{Interfacial dynamics under thermocapillary effects}
Thermocapillary, or Marangoni, effects refer to interfacial flows driven by surface tension gradients arising from temperature variations, and they govern interfacial dynamics under thermal forcing to a significant extent. We conduct simulations of thermocapillary-driven interfacial dynamics at three thermal intensities imposed on the right wall to validate the ability of the proposed model and numerical scheme to resolve such phenomena.

The simulation domain, initial conditions, and physical parameters of the model remain identical to those described in the previous subsection. The boundary conditions for the velocity, chemical potential, and phase field are also identical to those prescribed there. For the temperature, however, the right wall is maintained at a constant temperature $\theta\in\{1,2,3\}$, the left wall is held at $\theta=0$, and the top and bottom walls are thermally insulated.

\begin{figure}[!t]
	\centering
	\includegraphics[width=1.0\textwidth]{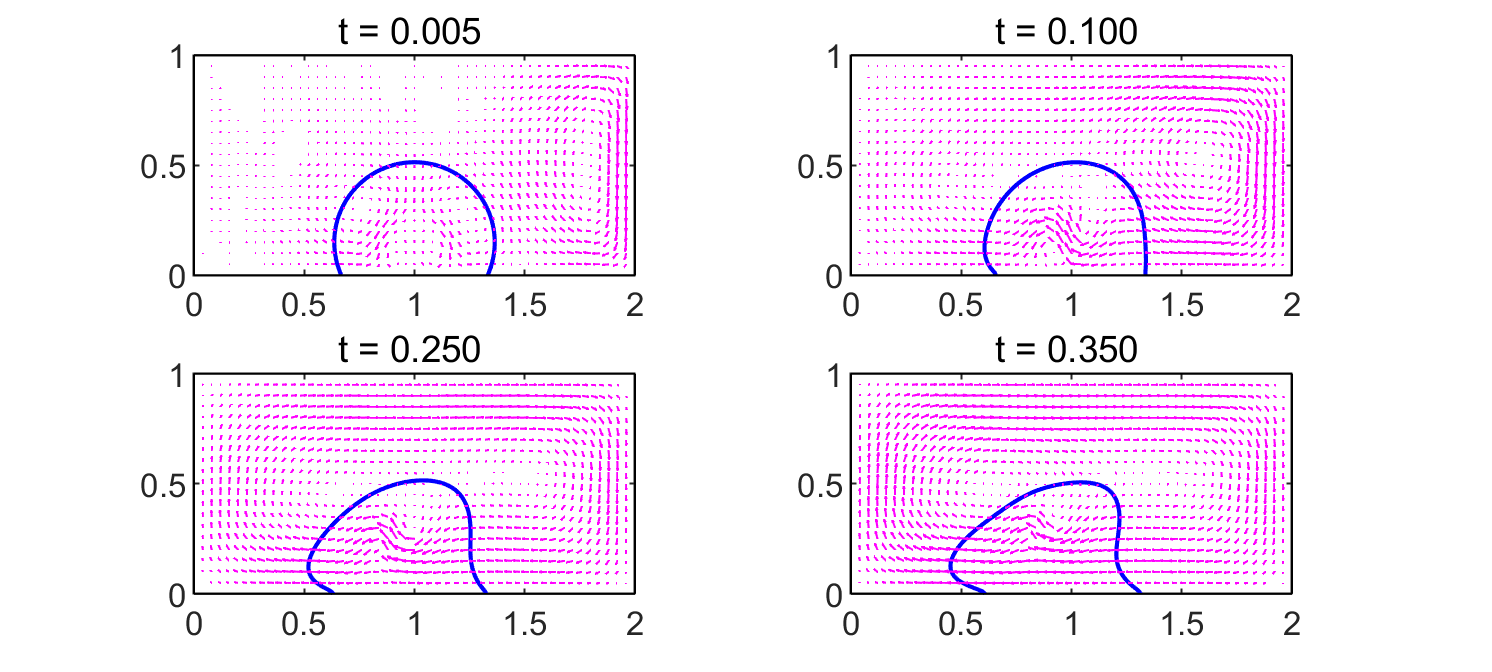}
            \setlength{\abovecaptionskip}{-0.6cm} 
	\setlength{\belowcaptionskip}{0.0cm}
	\caption{Snapshots of the velocity vectors and bubble interface under right-wall heating with $\theta=1$.}
	\label{fig.velocity1}
\end{figure}

\begin{figure}[!t]
	\centering
	\includegraphics[width=1.0\textwidth]{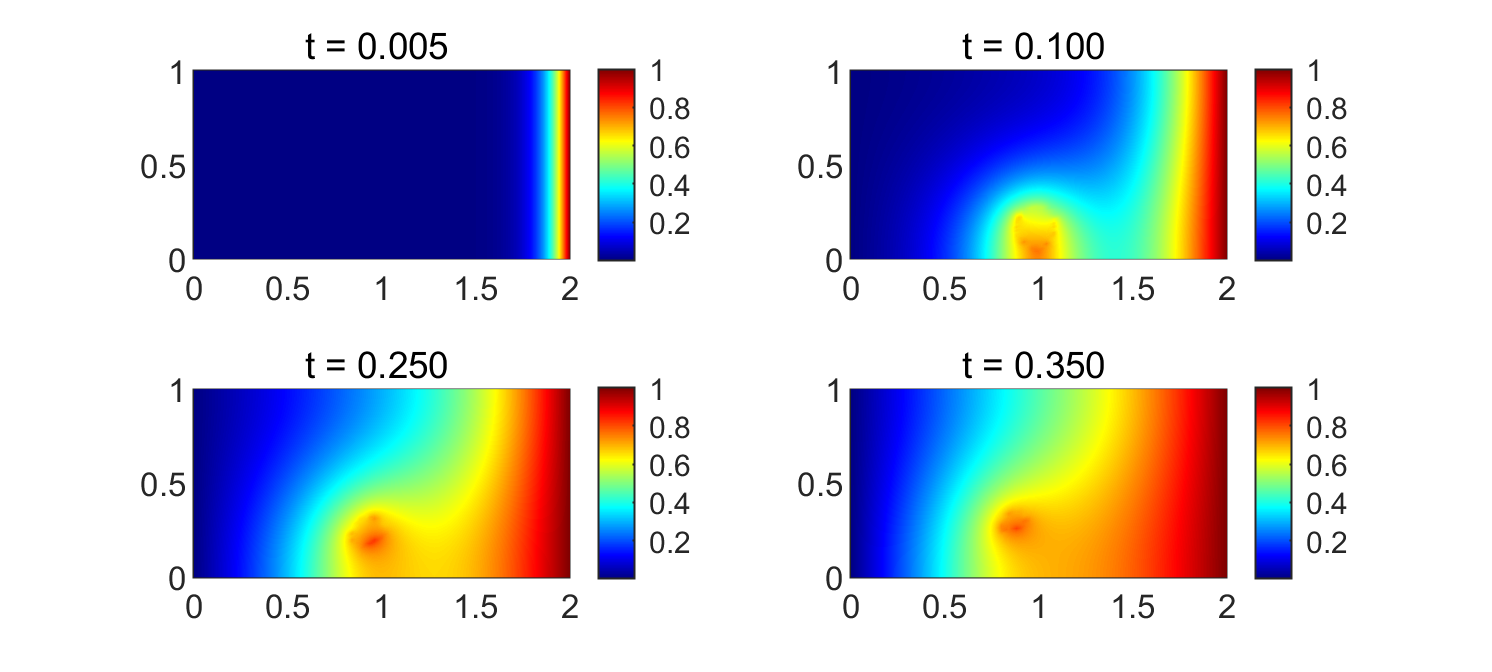}
            \setlength{\abovecaptionskip}{-0.6cm} 
	\setlength{\belowcaptionskip}{0.0cm}
	\caption{Snapshots of the temperature field $\theta$ under right-wall heating with $\theta=1$.}
	\label{fig.temperature1}
\end{figure}

\begin{figure}[!t]
	\centering
	\includegraphics[width=1.0\textwidth]{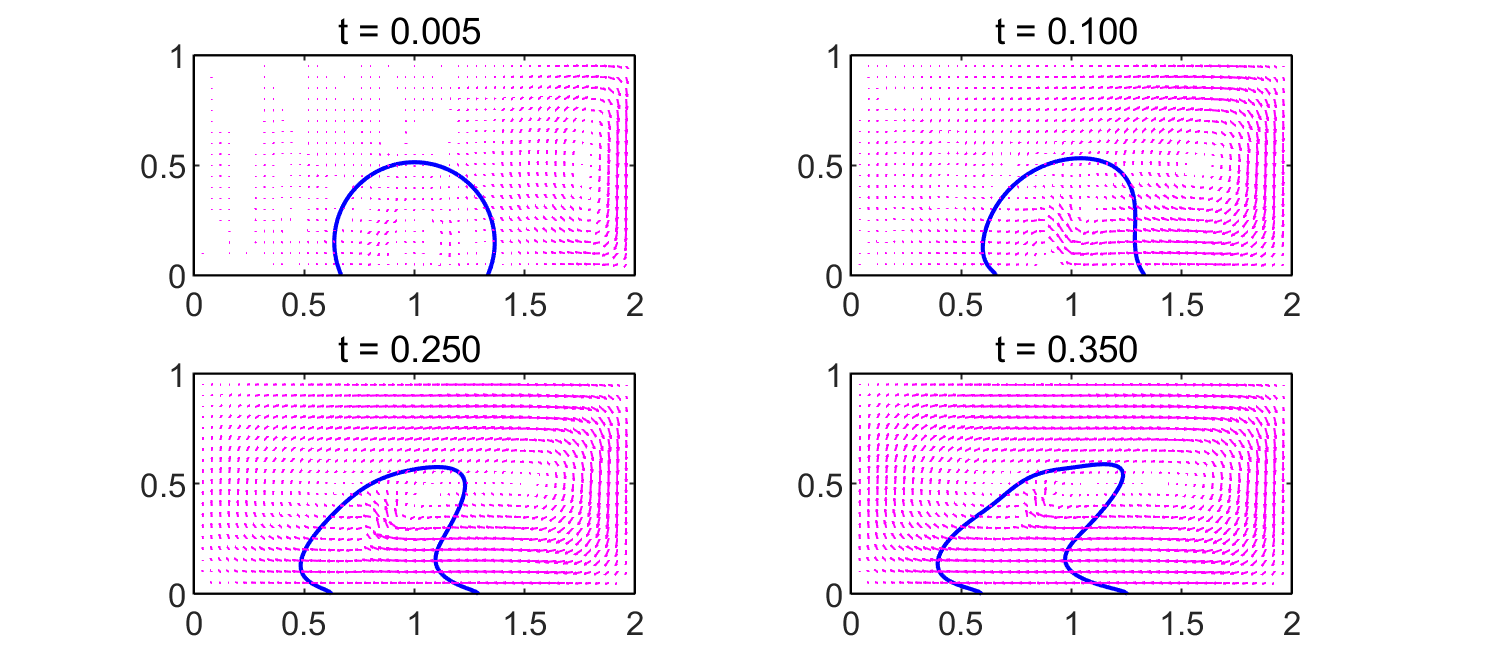}
            \setlength{\abovecaptionskip}{-0.6cm} 
	\setlength{\belowcaptionskip}{0.0cm}
	\caption{Snapshots of the velocity vectors and bubble interface under right-wall heating with $\theta=2$.}
	\label{fig.velocity2}
\end{figure}

\begin{figure}[!t]
	\centering
	\includegraphics[width=1.0\textwidth]{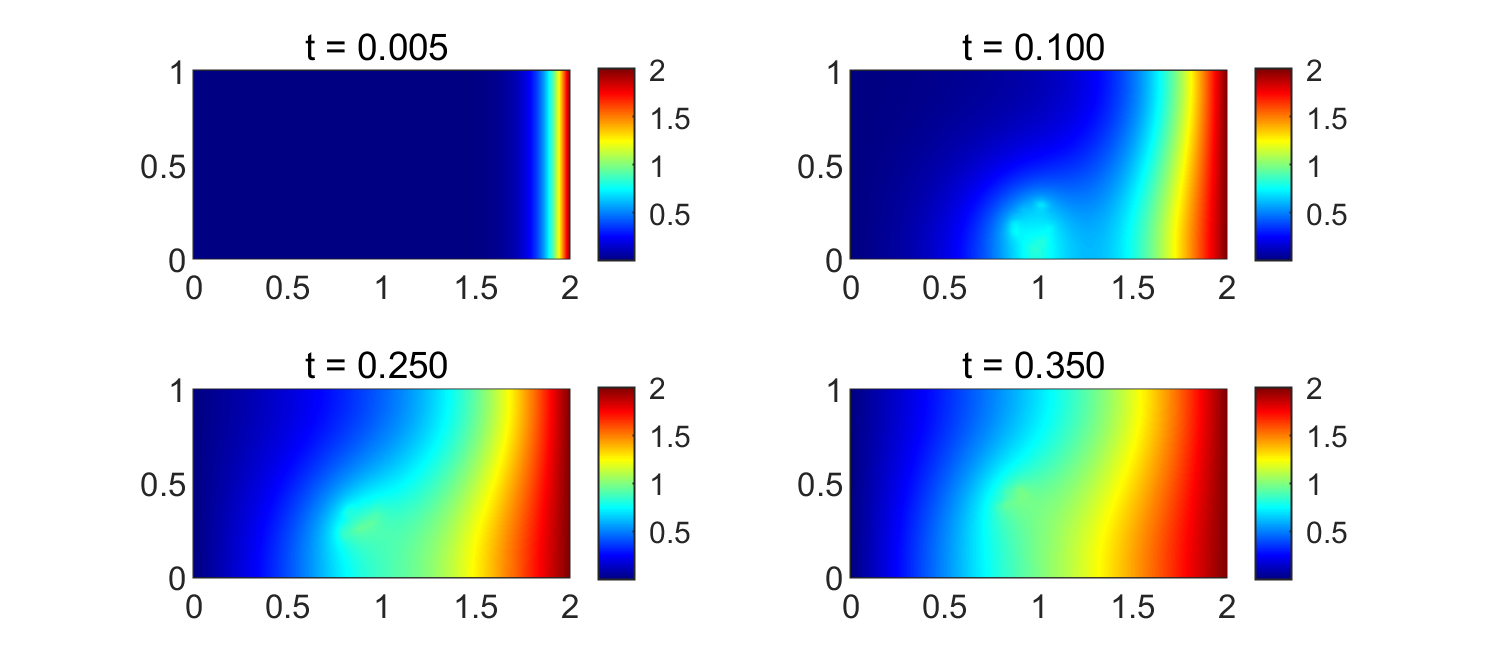}
            \setlength{\abovecaptionskip}{-0.6cm} 
	\setlength{\belowcaptionskip}{0.0cm}
	\caption{Snapshots of the temperature field $\theta$ under right-wall heating with $\theta=2$.}
	\label{fig.temperature2}
\end{figure}

\begin{figure}[!t]
	\centering
	\includegraphics[width=1.0\textwidth]{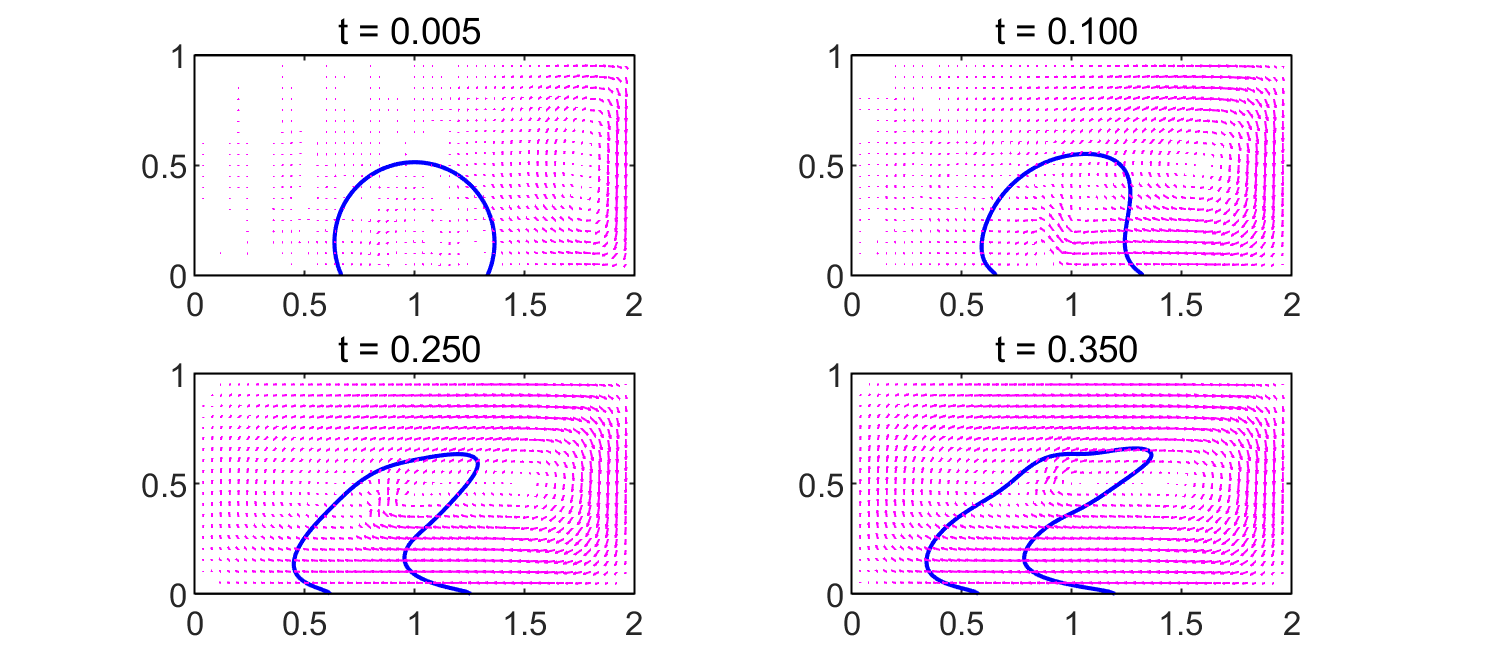}
            \setlength{\abovecaptionskip}{-0.6cm} 
	\setlength{\belowcaptionskip}{0.0cm}
	\caption{Snapshots of the velocity vectors and bubble interface under right-wall heating with $\theta=3$.}
	\label{fig.velocity3}
\end{figure}

\begin{figure}[!t]
	\centering
	\includegraphics[width=1.0\textwidth]{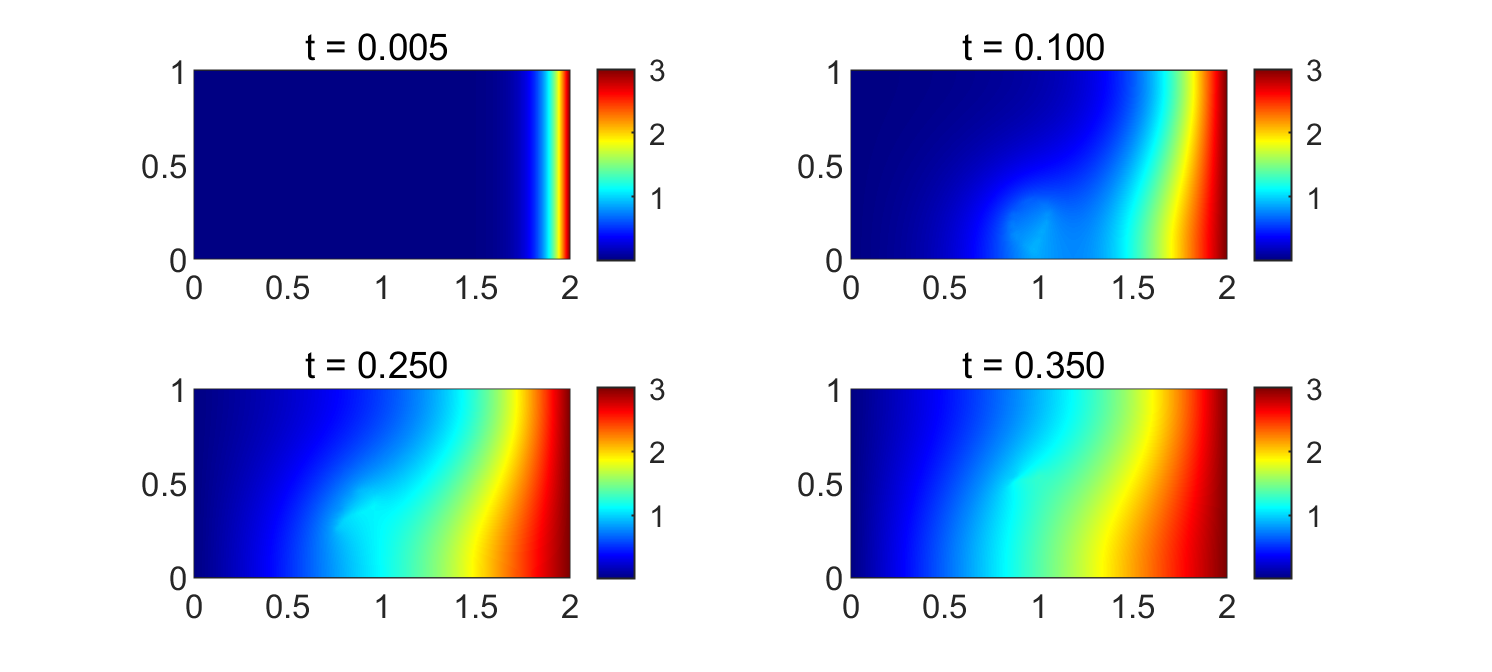}
            \setlength{\abovecaptionskip}{-0.6cm} 
	\setlength{\belowcaptionskip}{0.0cm}
	\caption{Snapshots of the temperature field $\theta$ under right-wall heating with $\theta=3$.}
	\label{fig.temperature3}
\end{figure}

Figs. \ref{fig.velocity1}--\ref{fig.temperature3}  show the evolution of the velocity vectors, the bubble interface, and the temperature field at selected times $t=0.005, 0.1,0.25, 0.35$ for the cases with different right-wall heating conditions, $\theta=1$, $2$, and $3$, respectively. It can be seen that in all three cases, the initial interface is a circular arc intersecting the bottom wall. As thermocapillary forces develop, the droplet undergoes asymmetric deformation driven by Marangoni stresses: the horizontal temperature gradient imposed by the right-wall heating induces surface-tension variations along the interface, which in turn generate tangential stresses. These stresses drive interfacial flows that redistribute momentum and progressively stretch the droplet toward the cold side, causing it to bend into a crescent-like structure. Meanwhile, the induced convection amplifies the interfacial deformation, forming a recirculating roll in the velocity field. Specifically, we have the following conclusions:
\begin{itemize}
    \item[(i)] For $\theta = 1$ (Figs. \ref{fig.velocity1}--\ref{fig.temperature1}), the imposed temperature gradient is relatively weak, and only a mild Marangoni flow develops. The droplet deforms slowly and retains a shape close to the initial hemisphere, with a weak recirculating roll confined to the lower-right region. 
    
    \item[(ii)] For $\theta = 2$ (Figs. \ref{fig.velocity2}--\ref{fig.temperature2}), a stronger temperature gradient enhances the Marangoni stresses. The droplet stretches noticeably toward the cold side and develops a pronounced crescent-like shape, while a well-defined recirculating roll occupies most of the domain. 
    
    \item[(iii)] For $\theta = 3$ (Figs. \ref{fig.velocity3}--\ref{fig.temperature3}), the strongest heating produces intense Marangoni stresses. The droplet deforms severely, bending into an elongated crescent with a thin tail extending toward the cold side, and the recirculating roll fills the entire domain. Meanwhile, the temperature field is gradually distorted by the evolving droplet shape and the associated convective roll. 
\end{itemize}




\subsection{Thermally driven convection in a stratified two-phase cavity}
In stratified two-phase flows, two immiscible fluids are initially separated by a flat horizontal interface. While this layered configuration remains stable under isothermal conditions, an imposed horizontal temperature gradient induces thermally driven convection and interfacial stresses that destabilize the interface and drive it into curled, vortex-like structures. Capturing this transition is essential for predicting interfacial transport in two-phase flows. Here we perform a three-dimensional simulation using the Ni-CHNS system to demonstrate how the proposed scheme captures the evolution of an initially flat interface under lateral heating.

The three-dimensional simulation domain is set as $\Omega=(0,1)^3$. The initial phase field, velocity field, and temperature field are specified as follows:
\begin{equation*}
	\phi_{0}(\bm{x})=-\tanh\left( \frac{z-0.5+0.001\cos(4\pi x)\cos(4\pi y)}{\varepsilon}\right),~\bm{u}_0(\bm{x})=\bm{0},~ \theta_{0}(\bm{x}) = 2x.
\end{equation*}
The model physical parameters are set as
\begin{equation*}      \rho_1=1000,~\rho_2=100,~\nu_1=0.1,~\nu_2=0.01,~\varepsilon=0.02,
  ~\lambda=0.21,~\kappa=M=1,~\bm{g}=(0,0,9.81)^\top.
\end{equation*}
The phase field and chemical potential satisfy no-flux conditions, and the velocity field is subject to no-slip conditions. Natural convection is induced by an imposed horizontal temperature gradient, with the right and left boundaries held at $\theta=2$ and $\theta=0$, respectively, and adiabatic (zero-heat-flux) conditions imposed on the remaining boundaries.

\begin{figure}[!t]
	\centering
	\includegraphics[width=0.41\linewidth]{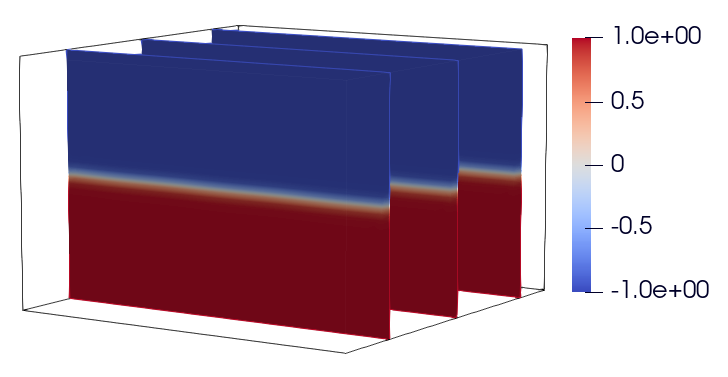}
	\includegraphics[width=0.41\linewidth]{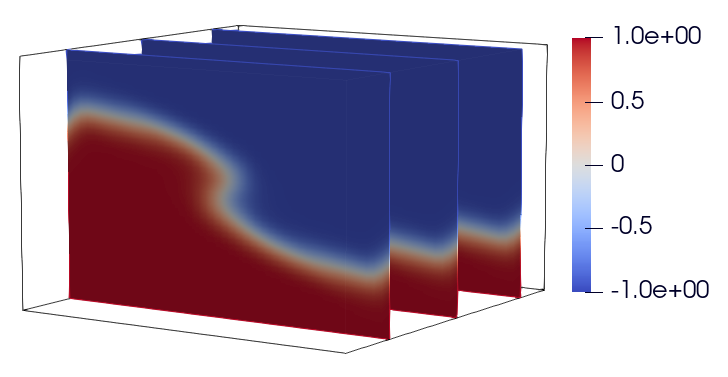}	
	\par\vspace{0.8ex}
	\includegraphics[width=0.41\linewidth]{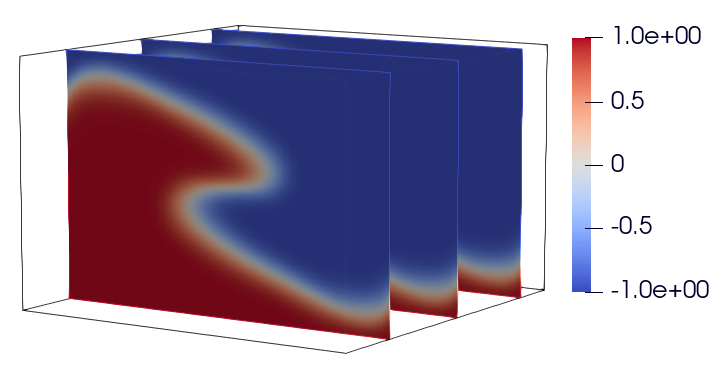}
	\includegraphics[width=0.41\linewidth]{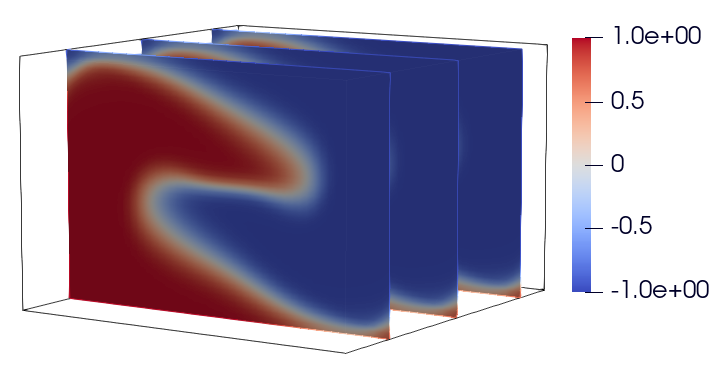}	
	\caption{Snapshots of the phase field $\phi$ on selected parallel slices at  $t=0.01, 0.1, 0.2, 0.3$.}
    \label{fig.3Dphase}
\end{figure}

\begin{figure}[!t]
	\centering
	\includegraphics[width=0.41\linewidth]{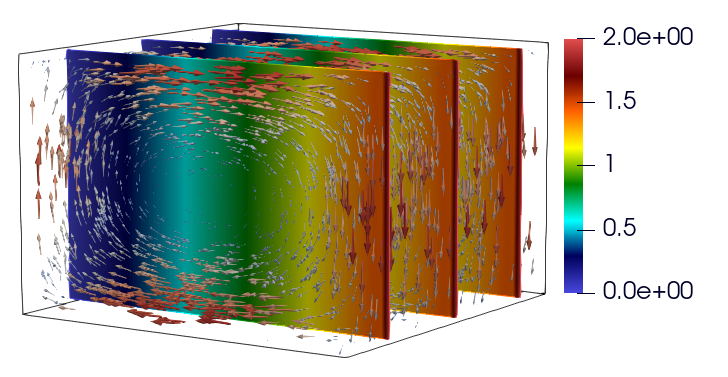}
	\includegraphics[width=0.41\linewidth]{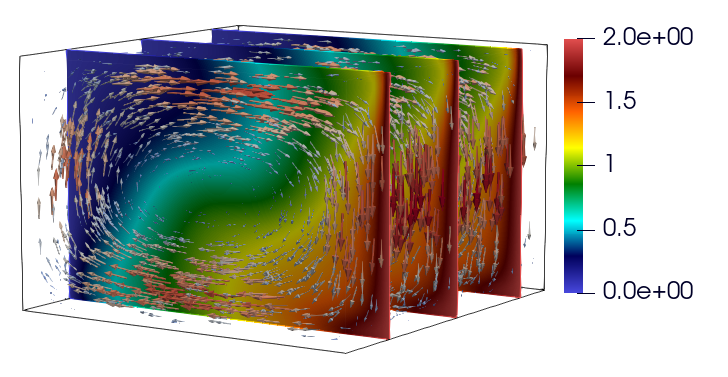}	
	\par\vspace{0.8ex}
	\includegraphics[width=0.41\linewidth]{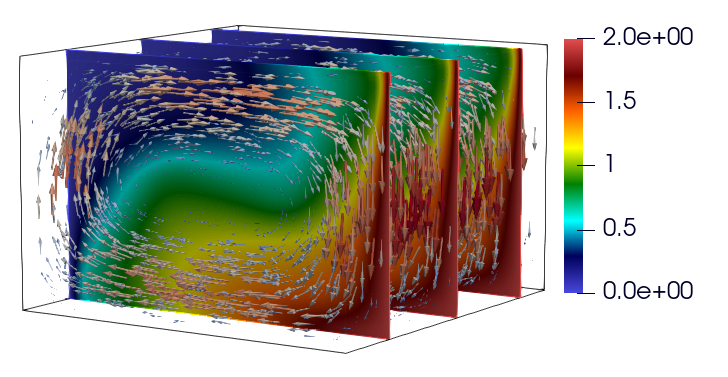}
	\includegraphics[width=0.41\linewidth]{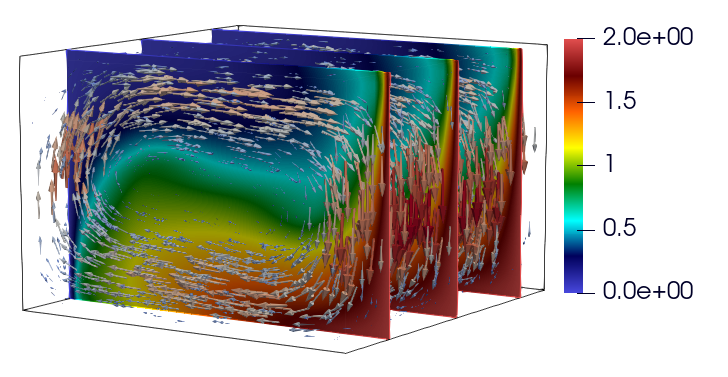}
	\caption{Snapshots of the temperature field and velocity vectors on selected parallel slices at $t=0.01, 0.1, 0.2, 0.3$.}	
    \label{fig.3Dtemperature}
\end{figure}

In the simulation, the mesh parameters are set to $\tau=0.005$ and $h=0.02$. Fig. \ref{fig.3Dphase} illustrates the evolution of the phase
field $\phi$ on three selected parallel vertical cross-sections at $y=0.2$, $0.5$, and $0.8$. Fig. \ref{fig.3Dtemperature} shows the corresponding temperature field $\theta$ with the velocity vectors superimposed. Basically, we have the following observations: (i) Initially, a nearly horizontal interface at $z=0.5$ separates the lower phase from the upper phase, and the temperature varies primarily in the horizontal direction between the cold left wall and the heated right wall; (ii) As natural convection develops, the velocity vectors trace a large circulation roll, and the initially near-vertical isotherms bend across the interior of the cavity. Over the same period, the interface rises on the cold side and descends on the heated side, forming a broad slope between the two walls; (iii) At later times, the circulation carries fluid from opposite sidewalls deep into the cavity interior, creating a pronounced S-shaped distortion of the temperature distribution. Meanwhile, the tilted interface undergoes substantial folding: the raised portion of the lower phase extends horizontally toward the right sidewall, while the upper phase penetrates beneath it toward the left sidewall. 

\section{Concluding remarks}
In this work, we develop a second-order fully discrete finite element scheme for the thermodynamically consistent Ni-CHNS system with non-matching densities. The proposed scheme synergistically combines the SAV method, the ZEC strategy, and a modified pressure-stabilization technique, and thus enjoys unique solvability, computational efficiency (i.e., linearity, decoupling of the multi-physics fields, and mostly constant-coefficient discrete systems), and unconditional energy stability. In particular, at each time level, the different physical fields (including the phase field, the velocity field, and the temperature field) can be solved fully independently and therefore in parallel. Moreover, the discrete linear algebraic systems corresponding to the components within each physical field share the same coefficient matrix, so only one assembly is required per field at each time level.

We have established the unconditional energy stability of the fully discrete scheme through rigorous theoretical analysis, ensuring that the numerical solution is consistent with the law of energy dissipation. A series of numerical experiments is conducted to verify the numerical accuracy and computational efficiency of the proposed scheme. In addition, the numerical results also demonstrate the validity of the proposed scheme and highlight the additional complexity inherent in non-isothermal multiphase dynamics. As noted in Remark \ref{rem:positivity}, we introduce a simple and flexible cut-off approach to ensure the physical boundedness of the numerical density and viscosity. Although such approach is widely adopted in many science and engineering applications \cite{JCP_2024_Zhang,JCP_2024_Wang,JCP_2025_Zhang,SCM_2022_Chen,SISC_Li_2020,JSC_Yang_2022,JCP_Lu_2013,CMAME_Rui_2013}, developing a bound-preserving and simultaneously energy-stable linear scheme remains an interesting and challenging topic.

\section*{Declaration of competing interest} The authors declare that they have no competing interests.

\section*{Acknowledgements}
This work was supported in part by the National Natural Science Foundation of China (No. 12131014), by the Natural Science Foundation of Shandong Province (No. ZR2024MA023), and by the Shandong Provincial Key Laboratory of Stochastic System Control and Scientific Computing. 

\bibliographystyle{elsarticle-num}
\bibliography{references.bib}

 \end{document}